\documentclass[11pt]{article}

\usepackage[T1]{fontenc}
\usepackage[letterpaper,margin=1in]{geometry}
\usepackage{amsmath,amssymb,amsthm,mathtools}
\usepackage{booktabs,array,tabularx}
\newcolumntype{Y}{>{\raggedright\arraybackslash}X}
\usepackage{newtxtext,newtxmath} 
\usepackage{enumitem}
\usepackage{microtype}
\usepackage{xcolor}
\definecolor{revisionblue}{RGB}{50,130,190}
\usepackage{float}
\usepackage[hidelinks]{hyperref}
\setlist{topsep=.5ex,itemsep=.2ex,parsep=.2ex}
\allowdisplaybreaks[2]

\newtheorem{theorem}{Theorem}[section]
\newtheorem{proposition}[theorem]{Proposition}
\newtheorem{lemma}[theorem]{Lemma}
\newtheorem{corollary}[theorem]{Corollary}
\theoremstyle{definition}
\newtheorem{definition}[theorem]{Definition}
\newtheorem{example}[theorem]{Example}
\theoremstyle{remark}

\numberwithin{equation}{section}

\newcommand{\C}{\mathbb C}

\newcommand{\one}{\mathbf 1}

\newcommand{\cA}{\mathcal A}
\newcommand{\cF}{\mathcal F}

\newcommand{\HC}{\mathrm{ind}}
\newcommand{\MD}{\mathrm{match}}

\newcommand{\doi}[1]{\href{https://doi.org/#1}{doi:\,\detokenize{#1}}}

\title{\bfseries A Complete Hierarchy of Local Lemmas}
\author{%
    Dimitris Achlioptas\\
	University of Athens\\
	\texttt{optas@di.uoa.gr}
    \and
    Konstantinos Kritharidis\\
	National Technical University of Athens\\
	\texttt{el21045@mail.ntua.gr}
	\and
    Kostas Zampetakis\\
	Bielefeld University\\
	\texttt{kzampeta@math.uni-bielefeld.de}
}
\date{}
\hypersetup{
	pdftitle={A Complete Hierarchy of Local Lemmas},
	pdfauthor={Dimitris Achlioptas, Konstantinos Kritharidis, Kostas Zampetakis},
	pdfkeywords={Lovasz Local Lemma, Shearer's criterion, independence polynomial, lattices, finite-memory certificates, self-avoiding walks, local deletion recursions, complex zeros}
}

\begin{document}
	\hypersetup{pageanchor=false}
	\begin{titlepage}
		\maketitle
		\thispagestyle{empty}
		\begin{abstract}
			\normalsize
The Lov\'asz Local Lemma gives sufficient conditions for avoiding a family
of bad events, while Shearer's theorem characterizes exactly which event
probabilities a dependency graph can support. For an infinite graph, its
uniform Shearer threshold is the supremum of the common probabilities for
which avoidance is guaranteed on every finite induced subgraph. Computing
the threshold of a finite region gives an upper bound, but a lower bound
must apply to all finite regions simultaneously. Stronger local lemmas
have yielded improved lower bounds for lattice dependency graphs. We
establish a hierarchy of such conditions that converges to the exact
threshold.

The hierarchy comes from the deletion recursion for the independence
polynomial. Unfolding this recursion gives walks that remember previously
deleted vertices. At level $q$, we retain only the deletions made during
the last $q$ steps. Forgetting allows additional continuations, so the
resulting certificate inequalities remain sufficient for Shearer's
condition. Level zero is the asymmetric Local Lemma. Our main theorem is
that, for every locally finite graph and every fixed choice of neighbor
orders, the uniform thresholds certified by these inequalities increase
to the exact Shearer threshold as $q$ grows. Thus the information discarded
at every step does not leave a permanent gap between the hierarchy and
Shearer's criterion.

When the memory systems have effectively generated finite presentations,
this convergence yields a terminating algorithm that encloses the
threshold in a rational interval of any prescribed width, with an exactly
checkable certificate for the lower endpoint. In particular, this applies
to every periodic lattice specified by a finite translation cell and
finite neighbor lists. The construction does not require a separate
argument for each lattice. Explicit computations illustrate the strength
of the certificates at moderate memory.

The argument extends to polynomial families with positive local deletion
identities, including matchings, hypergraph matchings, and clique
packings. The certificates also establish complex zero-free polydiscs,
supplying certified regions for interpolation algorithms.

\end{abstract}
		
	\end{titlepage}
	\pagenumbering{roman}
	\hypersetup{pageanchor=true}
	\setcounter{tocdepth}{2}
	\tableofcontents
	\clearpage
	\pagenumbering{arabic}
	
	% ===== MAIN: 01_introduction.tex =====
		\section{Introduction}
\label{sec:intro}

Suppose that each vertex $v$ of a finite graph $G$ carries a bad event
$A_v$ with $\Pr(A_v)\le p_v$, and that $G$ is a dependency graph: each
$A_v$ is independent of the collection of events at its non-neighbors.
The Lov\'asz Local Lemma (LLL)~\cite{erdos-lovasz} gives a local sufficient
condition under which, with positive probability, none of these events
occurs. Shearer's theorem~\cite{shearer} determines the exact condition.
Writing
\[
Z_G(\mathbf z)=\sum_{I\text{ independent in }G}\prod_{v\in I}z_v
\]
for the independence polynomial the
condition is $Z_{G[U]}(-\mathbf p)>0$ for every $U\subseteq V(G)$. Notice
that the empty set counts as independent, and under negative arguments 
the terms of $Z$ alternate signs according to the parity of~$|I|$, and thus, establishing the
above positivity condition is rather non-trivial.
Moreover, it turns out the condition is both necessary and sufficient for positive avoidance probability to be
guaranteed for every event family with the specified dependency graph and
probability bounds. A Local Lemma is therefore a sufficient condition for
this simultaneous positivity.

Positivity also arises naturally in statistical physics. At positive values of
	its variables, which physicists call \emph{activities}, the independence
	polynomial is the partition function of the \emph{hard-core model}. That is, $Z_G( \mathbf{p})$ is the
	normalizing constant for the distribution on independent sets, assigning weight $\prod_{i \in I} p_i >0 $ to independent set~$I$. In the theory
	of Lee and Yang \cite{lee-yang, yang-lee}, a phase transition can occur only where 
    \emph{complex} zeros of
	the partition functions accumulate as the system grows, so the location of
	these zeros is of central interest.
    Scott and Sokal~\cite{scott-sokal} also showed that these two views are really one:
	Shearer's condition holds exactly when $Z_G$ has no zero in the
	polydisc $\{\mathbf z\in\C^V:|z_v|\le p_v\text{ for all }v\}$.
    The reason is that the negative direction is
	the ``worst'' one. The Taylor coefficients of $\log Z_G$ at the origin, known as
	Mayer coefficients, alternate in sign with their degree, so at $-\mathbf p$
	all the terms of the series have the same sign, while at any other point of
	the polydisc the terms are no larger in modulus. In fact
	$|Z_G(\mathbf z)|\ge Z_G(-\mathbf p)$ throughout the polydisc, and there
	$\log Z_G$ is analytic with an absolutely convergent Taylor series. Thus the
	parameters $\mathbf p$ at which all bad events can always be avoided are
	exactly the radii of the zero-free polydiscs of the hard-core model.
    Positivity
	on a single real segment therefore controls a whole complex neighborhood
	of the origin.

	  The above leads us naturally to infinite graphs.
	A phase transition is a phenomenon of the infinite system: on a finite graph
	the partition function is a polynomial with positive coefficients, so its
	logarithm is analytic at every positive activity, and a singularity can only
	emerge in the limit of growing regions. 
 For an infinite
$G$ the
\emph{uniform Shearer threshold} $\lambda_c(G)$ is the supremum of the
common probabilities for which Shearer's condition holds on every finite
region. Equivalently, writing $U\Subset V(G)$ for a finite vertex set,
\begin{equation}\label{eq:intro-question}
\lambda_c(G)=\inf_{U\Subset V(G)}\lambda_c(G[U]).
\end{equation}
Here the problem changes character. A zero of the polynomial of one
finite region gives an upper bound on the threshold. A lower bound,
which is what an avoidance guarantee needs, must control all finite
regions at once. Computing larger and larger regions does not by itself
certify such a bound: a region not yet examined may have a smaller
threshold.

	Even on finite graphs, deciding positivity of $Z$ on every subgraph is
	\#P-hard~\cite{harvey-srivastava-vondrak, galanis-goldberg-stefankovic}, so one wants sufficient
	conditions that are easy to verify, and LLL is the classical
	example. In this paper we construct a hierarchy of such conditions,
	indexed by an integer $q\ge0$ that measures an amount of memory. Level
	zero is the asymmetric Local Lemma, and every level is a system of
	inequalities of the same simple form, solved by iteration and checkable in
	exact arithmetic. Our main theorem is that the hierarchy is
	\emph{complete}: as $q$ grows, the largest common value of the $p_v$
	certified at level~$q$ converges to the exact threshold, at an explicit
	rate. As a consequence, the threshold of a lattice, which is an infimum
	over infinitely many finite regions, can be computed to any desired
	accuracy. The ideas are elementary, and the rest of this introduction
	develops them, starting from the simplest recursion for the independence
	polynomial.

% The effort to strengthen the Local Lemma already includes this lattice
% problem. Kolipaka, Szegedy, and Xu's decomposition conditions~\cite{kolipaka-szegedy-xu}, interpolate between the
% asymmetric Local Lemma and Shearer's criterion; among their applications
% is the square-lattice lower bound $0.113$. Achlioptas and Zampetakis
% subsequently developed so-called nonbacktracking local lemmas~\cite{achlioptas-zampetakis-icalp}
% and reported further lattice bounds. The question
% is not only whether one can improve individual bounds, but whether a
% systematically strengthening family of finite certificates can recover
% the exact threshold. We prove convergence for a \emph{bounded-memory
% hierarchy} defined here. Its levels need not coincide with those of the
% earlier walk relaxations.

Our construction applies to locally finite graphs, with any fixed
choice of neighbor orders. At level $q$ a walk remembers only the
deletions made during its last $q$ steps. Forgetting makes the resulting
criterion more restrictive than Shearer's, but we prove that this loss
vanishes as $q$ increases. On every \emph{periodic lattice} described by a
finite translation cell and finite neighbor lists, each level is an
effectively constructible finite system of inequalities. Consequently,
the threshold can be enclosed in a rational interval of any prescribed
width, with a certificate for its lower endpoint. Neither the construction
nor the convergence proof is specific to the lattices in our computations.
We first explain the independent-set case; the formal development then
identifies the deletion rules to which the same argument applies.

\subsection{From a recursion to a tree of walks}

Let $Z_U=Z_{G[U]}$, and let $N[v]$ consist of $v$ and its neighbors.
An independent set in $U$ either omits $v$, or contains $v$ and no other
vertex of $N[v]$. Hence
\begin{equation}\label{eq:intro-examples}
Z_U=Z_{U\setminus\{v\}}+z_v Z_{U\setminus N[v]}.
\end{equation}
For the moment give every vertex the same probability $p$ and write
$P_U=Z_U(-p\one)$. At these arguments the second term is subtracted.
The fraction of $P_{U\setminus\{v\}}$ that it removes is the
\emph{deletion ratio}
\[
X_{U,v}=1-\frac{P_U}{P_{U\setminus\{v\}}}
       =\frac{pP_{U\setminus N[v]}}{P_{U\setminus\{v\}}}.
\]
Since $P_U=(1-X_{U,v})P_{U\setminus\{v\}}$ and $P_\varnothing=1$,
positivity on all regions is equivalent to all these ratios being
well defined and lying in $[0,1)$. Controlling a ratio thus amounts to
controlling the loss incurred when one vertex is added. This also has
a probabilistic meaning. In Shearer's extremal event family, where
adjacent bad events are disjoint, $P_U$ is the probability that all
events in $U$ are avoided. The ratio $X_{U,v}$ is then the conditional
probability of $A_v$ given that every other event in $U$ is avoided.
The messages below bound these conditional probabilities.

Fix an order on the neighbors of every vertex, and list the neighbors
of $v$ in $U$ as $u_1,\ldots,u_k$. Remove them from $U\setminus\{v\}$
one at a time, putting $U_i=U\setminus\{v,u_1,\ldots,u_{i-1}\}$.
The successive ratios telescope, giving
\begin{equation}\label{eq:intro-normalized-recursion}
X_{U,v}=p\prod_{i=1}^k(1-X_{U_i,u_i})^{-1}.
\end{equation}
Every ratio on the right belongs to a smaller region and can be further expanded
in the same way. The resulting computation is a tree: a node receiving
messages $m_1,\ldots,m_k$ from its children sends
$p\prod_i(1-m_i)^{-1}$ to its parent, and a leaf sends $p$.

The nodes can be read as walks in $G[U]$. A step from $v$ to $u_i$
deletes $v$ and all the neighbors preceding $u_i$ in the local order;
we call those preceding neighbors \emph{spurned}. The walk may never
visit a deleted vertex. Thus the exact computation tree consists of
self-avoiding walks that also avoid every previously spurned vertex.
Evaluating from the leaves computes the exact deletion ratio at the
root. Moreover, enlarging this tree can only increase its messages:
the update is increasing in each child message, and an additional child
contributes a factor at least one. If we can keep the messages of a
larger tree below one, then those of the exact tree are below one as
well. This is the comparison on which the certificates rest.

\subsection{Walks with bounded memory}

The price of exactness is that a walk must remember everything it has
deleted. Fix $q\ge0$ and instead require a walk to avoid only the
vertices deleted by its last $q$ steps. Before a step is taken, its
legality is tested against this entire retained history; only afterward
is the oldest step forgotten. Every exact walk is allowed, but older
deletions may become available again. The resulting tree therefore
contains the exact computation tree and gives an upper bound on its
messages.

Forgetting creates an apparent difficulty: a walk can now continue
forever, for example around a cycle longer than its memory. We have
replaced a finite computation tree by a possibly infinite tree, with no
leaves from which to evaluate it. The useful fact is that the subtree
below a node depends only on the last $q$ steps, or the entire walk if
it is shorter. Call this its \emph{state}. On a finite $n$-vertex graph
of maximum degree $\Delta$, there are at most
$n\sum_{j=0}^q\Delta^j$ states. On a periodic lattice with
translation-invariant neighbor orders there are finitely many states
up to translation, because a state can start in one of finitely many
vertex types and take only $q$ steps.

We can therefore bound all nodes with the same state by one number.
A \emph{memory-$q$ certificate} at $p$ assigns $x_s\in[0,1)$ to the
states and satisfies
\begin{equation}\label{eq:intro-memory-system}
p\prod_{s\to s'}(1-x_{s'})^{-1}\le x_s
\qquad\text{for every state }s,
\end{equation}
where there is one factor for each legal continuation, with its
multiplicity. Give each node of an exact computation tree the number
of its retained state. The node's full history has deleted at least
as much as the state, so induction from the leaves bounds its true
message by that number. One certificate on $G$ consequently proves
positivity on every finite region, without enumerating those regions.

The inequalities also explain how to interpret the infinite tree.
Iterating their right-hand side from zero gives an increasing sequence,
bounded by every certificate. Its limit is the least fixed point and
is the limit of the messages on finite-depth truncations. A fixed point
is itself a certificate, so using inequalities rather than equalities
does not change the threshold. It does, however, make verification
possible: a rational vector satisfying the inequalities can be checked
exactly. All denominators $1-x_s$ are positive, so clearing them
reduces each certificate inequality to an integer comparison. At any activity strictly below a certified one, finitely many
outward-rounded iterations find such a vector on a finite presentation
(Lemma~\ref{lem:quantitative-search}). Apparent convergence of a
floating-point iteration alone is not a certificate.

The first two levels explain the relation to familiar Local Lemmas.
At memory zero the state is just the current vertex, and every neighbor
is a legal continuation. Allowing nonuniform probabilities, the
inequalities become
\[
p_v\le x_v\prod_{u\in N(v)}(1-x_u),
\]
exactly the asymmetric Local Lemma. A single number $x_v$ bounds every
deletion ratio at $v$, regardless of the region or previous history.
This explains the auxiliary numbers in the classical Local Lemma:
forgetting the entire history forces the same bound to serve all
conditional avoidance probabilities at a vertex.
With memory one the states are oriented edges, together with vertices
for walks that have not yet moved. Keeping only the prohibition on
immediate backtracking, and ignoring spurned neighbors, gives
\[
p\le x_v\prod_{u\in N(v)}(1-x_{v\to u}),\qquad
p\le x_{v\to u}\prod_{w\in N(u)\setminus\{v\}}(1-x_{u\to w}).
\]
These are the nonbacktracking Local Lemma of Achlioptas and
Zampetakis~\cite{achlioptas-zampetakis-icalp}. For maximum degree
$\Delta\ge2$, the memory-zero choice $x_v=x$ gives
$p\le x(1-x)^\Delta$, with maximum
$\Delta^\Delta/(\Delta+1)^{\Delta+1}$. In the nonbacktracking system,
$x_{v\to u}=x$ and $x_v=x/(1-x)$ instead give
$p\le x(1-x)^{\Delta-1}$, whose supremum is
$(\Delta-1)^{\Delta-1}/\Delta^\Delta$, Shearer's optimal degree
bound~\cite{shearer}. For $\Delta=2$ take $x<1/2$ and pass to the
supremum. The full memory-one system also remembers spurned neighbors
and can be stronger. For  maximum degree one it is exact: the threshold
is $1/2$ when an edge is present, and one for a nonempty edgeless graph.

\subsection{Convergence and lattice certificates}

Write $\lambda_q(G)$ for the supremum of the probabilities certified
at memory $q$. Remembering another step removes continuations from the
tree, so a memory-$q$ certificate also gives a memory-$(q+1)$ certificate.
Thus $\lambda_0\le\lambda_1\le\cdots\le\lambda_c$. On a finite graph,
sufficient memory remembers every deletion. On an infinite graph this
argument does not apply: forgetting recurs at every depth, so improving
every finite truncation does not show that the infinite computation
approaches the exact one. Our main theorem resolves this issue.

\begin{theorem}[A complete hierarchy of Local Lemmas]
\label{thm:intro-main}\label{cor:intro-applications}
For every locally finite graph with fixed neighbor orders,
$\lambda_0\le\lambda_1\le\cdots\uparrow\lambda_c$. Memory zero is the
asymmetric Local Lemma, and for every $q\ge1$,
\begin{equation}\label{eq:intro-is-rate}
0\le\lambda_c(G)-\lambda_q(G)
\le\min\left\{\frac1q,\frac{\pi^2}{(q+1)^2}\right\}.
\end{equation}
The order $q^{-2}$ cannot be improved uniformly over graphs. Every
certificate is also valid for arbitrary, nonuniform moduli when $p$
in each row is replaced by the modulus at its endpoint.
\end{theorem}

The uniform lower-bound example is $C_{q+3}$: memory $q$ cannot detect
its cycle, and its certificate threshold is $1/4$, whereas the exact
threshold exceeds $1/4$ by at least $\pi^2/(16(q+3)^2)$
(Proposition~\ref{prop:cycle-rate}). This establishes worst-case tightness;
it does not assert a matching lower bound on any fixed lattice.

The convergence theorem has two algorithmic consequences
(Theorem~\ref{thm:compute-radius}). On a fixed lattice with explicitly
given translation-invariant neighbor orders, one can compute rational
endpoints $\ell\le\lambda_c\le u$, with $u-\ell\le\varepsilon$, in time
$\exp(O(\varepsilon^{-1/2}))$. The lower endpoint comes with a rational
certificate whose inequalities can be checked exactly; the upper endpoint
uses the convergence bound. On an $n$-vertex graph of maximum degree
$\Delta$, the same algorithm takes
$\operatorname{poly}(n,1/\varepsilon)(\Delta+1)^{O(\varepsilon^{-1/2})}$
time, with no symmetry assumption. For a complex rational $z$, let $B_z$ be its binary encoding length and
$\delta=\bigl||z|-\lambda_c(G)\bigr|>0$. Corollary~\ref{cor:finite-graph-algorithm}
and Theorem~\ref{thm:general-approximation} give a
$\operatorname{poly}(n,B_z,1/\delta)(\Delta+1)^{O(\delta^{-1/2})}$
test for membership of $z$ in the uniform Shearer disk
$\{z\in\C:|z|<\lambda_c(G)\}$. This concerns uniform activities 
$z\one$, not the full multivariate Shearer region.

For infinite graphs, the algorithm requires effective finite presentations
of the memory systems. A sufficient condition for finiteness is a group
with finitely many vertex orbits preserving the neighbor orders; an
algorithm to enumerate the resulting systems is a separate requirement.
Periodic graphs with lattice translations satisfy both conditions as shown in Proposition~\ref{prop:periodic-effective-presentation}.

\subsection{Other models, zero-freeness, and related work}
\label{sec:related-work}

What did the argument use about independent sets? Only the deletion
identity and the positive, monotone recursion it produces. For matchings,
a vertex is either unmatched or uses one incident edge, so
\[
Z_U=Z_{U\setminus\{v\}}+
\sum_{u\in N(v)\cap U}z_{vu}Z_{U\setminus\{v,u\}}.
\]
The same normalization gives a sum of reciprocals in place of a
product; its exact walks form Godsil's path tree~\cite{godsil-walks}.
Memory one recovers the Heilmann--Lieb bound
$1/(4(\Delta-1))$ for $\Delta\ge2$~\cite{heilmann-lieb}.
Section~\ref{sec:deletion-class} formulates the common deletion rule.
The convergence proof then applies to matchings, hypergraph matchings,
induced matchings, and clique packings, with details in
Appendix~\ref{app:applications}. 

% Every family in this framework is also
% a weighted independence polynomial on a conflict graph of options
% (Theorem~\ref{thm:abstract-polymer}); the site formulation specifies
% which history is remembered, rather than enlarging the class of
% uniform radii.

The same certificates provide a common zero-free neighborhood for all
finite regions, where the logarithm and its cluster expansion are controlled.
Our deletion criterion extends the Scott--Sokal equivalence to the other
models above. Cluster-expansion criteria for polymer gases have themselves
led to stronger Local Lemmas~\cite{bissacot-polymer,fernandez-procacci,bissacot}.

The distinction from depth-truncated computation trees is important.
Weitz~\cite{weitz} and Bayati, Gamarnik, Katz, Nair, and Tetali~\cite{bayati-matchings} truncate
walk length and bound the effect of the omitted part by correlation
decay. We truncate remembered history, allow the walks to continue
indefinitely, and prove convergence by monotonicity and averaging.

Harvey, Srivastava, and Vondr\'ak~\cite{harvey-srivastava-vondrak}
approximate the independence polynomial at complex activities whose
coordinatewise moduli lie with slack in Shearer's region, and use
this to test membership in the full multivariate region $S_G$. For an $n$-vertex graph of maximum
degree $\Delta\ge2$, a vector $\mathbf p\in(0,1)^{V(G)}$, and
$\alpha\in(0,1]$, their Theorem~1.3 returns a valid assertion
$\mathbf p\in S_G$ or $(1+\alpha)\mathbf p\notin S_G$ in time $
(n/\alpha)^{O(\sqrt{n/\alpha}\,\log\Delta)};$
either answer is permitted when both assertions hold. Our membership
result concerns uniform vectors $\mathbf p=p\one$:
Theorem~\ref{thm:general-approximation} and
Corollary~\ref{cor:finite-graph-algorithm} decide whether
$p<\lambda_c(G)$ or $p>\lambda_c(G)$ whenever
$\delta=|p-\lambda_c(G)|>0$, in time
$\operatorname{poly}(n,B_p,1/\delta)(\Delta+1)^{O(\delta^{-1/2})}$,
where $B_p$ is the binary encoding length of the rational input $p$,
and produce a rational memory certificate in the former case.
For bounded degree $\Delta \geq 2$, $\lambda_c(G)$ is bounded below by a constant independently
of $n$ and above by $1$, so additive gaps are a constant factor away from multiplicative gaps. Thus, for fixed degree and gap, our uniform test
has polynomial dependence on $n$, compared with the subexponential
bound for their multivariate test. The scope differs: their guarantee
allows arbitrary nonuniform vectors, whereas the running-time bound
above is for uniform activities.

Finally, zero-free discs are the input to Barvinok's interpolation
method~\cite{barvinok-book}: inside a strictly larger zero-free disc,
a short Taylor expansion of $\log Z$ approximates its value at the
target. Patel and Regts~\cite{patel-regts} compute the required
coefficients efficiently for suitable bounded-degree graph polynomials.
The deletion identity gives coefficient locality, placing multiplicative
families with bounded activation supports and efficient deletion data
within that framework (Appendix~\ref{app:algorithmic-proofs}). Our
certificates locate and verify the input disc; we do not claim a new
interpolation algorithm or a larger region of approximation.
Section~\ref{sec:memory-hierarchy} proves completeness, and
Section~\ref{sec:effectivity} gives the certified threshold algorithm.

\section{Deletion representations and exact computations}
\label{sec:deletion-class}\label{deletion-framework}

We now give the common formulation for the models described in the
introduction. The sites form a countable set $V$; a \emph{region}
$U\Subset V$ is a finite subset, and $U-v=U\setminus\{v\}$.
Variables $\mathbf z=(z_\tau)_{\tau\in T}$ are indexed by labels,
such as vertices, edges, or cliques. Nonnegative moduli
$\mathbf p=(p_\tau)$ specify the closed polydisc $|z_\tau|\le p_\tau$;
uniform moduli are written $t\one$.

\subsection{Polynomial families and local data}

\begin{definition}[Positive local deletion representation]
\label{deletion-definition}
A polynomial family $\mathcal Z=(Z_U)_{U\Subset V}$ has
$Z_\varnothing=1$ and $Z_U(\mathbf0)=1$.
A \emph{positive local deletion representation} $\mathcal R$ assigns
to each $v\in V$ a finite set $\cA(v)$ of \emph{options}.
Each option $a\in\cA(v)$ has the following data:
\begin{itemize}
\item finite sets $v\in A_{v,a}\subseteq D_{v,a}$, its
\emph{activation support} and \emph{deletion support};
\item a coefficient $c_{v,a}>0$ and a label $\tau(v,a)\in T$;
\item a total order $\prec_{v,a}$ on $D_{v,a}\setminus\{v\}$.
\end{itemize}
We assume $c_*:=\inf_{v,a}c_{v,a}>0$.
The option is available in $U\ni v$ when $A_{v,a}\subseteq U$.
For every region $U$ and $v\in U$ we require
\begin{equation}\label{deletion-identity}
Z_U(\mathbf z)=Z_{U-v}(\mathbf z)+
\sum_{\substack{a\in\cA(v)\\A_{v,a}\subseteq U}}
c_{v,a}z_{\tau(v,a)}Z_{U\setminus D_{v,a}}(\mathbf z).
\end{equation}
\end{definition}

All option data are fixed on $V$, not redefined on restriction to a
region. Labels may coincide, and distinct options with the same
supports may have different labels. Independent sets have one option
at $v$, with $A=\{v\}$, $D=N[v]$, $c=1$, and $\tau=v$;
matchings have one option per edge $e\ni v$, with $A=D=e$, $c=1$,
and $\tau=e$. Availability requires only $A$, not all of $D$;
sites of $D$ already absent need not be deleted again. Supports need
not be uniformly bounded. The orders specify telescoping, not the
polynomial identity. Induction gives nonnegative coefficients and
$\deg Z_U\le|U|$; real-rootedness is not assumed.

Define the region radius and the uniform radius of the family by
\begin{align}
R_U&=\sup\{t\ge0:Z_U(\mathbf z)\ne0
                 \text{ whenever }|z_\tau|\le t\},
\label{eq:finite-region-radius}\\
R=R(\mathcal Z)&=\inf_{U\Subset V}R_U.
\label{deletion-exact-radius}
\end{align}
Every $R_U$ is positive; it is infinite exactly for $Z_U\equiv1$.
Thus $R<\infty$ for a nonconstant family, but $R$ can be zero.
It depends only on $\mathcal Z$, whereas finite-memory thresholds may
depend on its representation and orders
(Appendix~\ref{app:K3-order-dependence}).

\paragraph{Relation to hard-core polymer gases.}\label{sec:polymer-relation}
Polymer models with finite activation and exclusion supports have such
representations (Proposition~\ref{prop:polymer-representation}).
Conversely, every family above is a weighted independence polynomial
on a conflict graph of rooted options, with the same uniform radius
(Theorem~\ref{thm:abstract-polymer}). Appendix~\ref{app:exact-proofs}
also treats the conditions for a polymer description directly on sites
when labels are shared.

\subsection{Deletion ratios and exact histories}
\label{sec:exact-histories}

Write $P_U(\mathbf p)=Z_U(-\mathbf p)$,
$X_{U,v}(\mathbf p)=1-P_U(\mathbf p)/P_{U-v}(\mathbf p)$, and
$L_{U,v}(\mathbf z)=1-Z_U(\mathbf z)/Z_{U-v}(\mathbf z)$ for the
negative-real and complex losses. At uniform moduli abbreviate these
by $P_U(t)$ and $X_{U,v}(t)$. For each available option, list
$(D_{v,a}\cap U)\setminus\{v\}$ as $u_1,\ldots,u_{k_a}$ in its fixed
order, and put $U_{a,i}=U\setminus\{v,u_1,\ldots,u_{i-1}\}$.
The same telescoping used in~\eqref{eq:intro-normalized-recursion} gives
\begin{equation}\label{deletion-exact-recursion}
X_{U,v}(\mathbf p)=
\sum_{\substack{a\in\cA(v)\\A_{v,a}\subseteq U}}
c_{v,a}p_{\tau(v,a)}
\prod_{i=1}^{k_a}(1-X_{U_{a,i},u_i}(\mathbf p))^{-1}.
\end{equation}
Empty products equal one; a row with no options equals zero.
A move along option $a$ from $v$ to $u\in D_{v,a}\setminus\{v\}$
has tag $(v,a,u)$ and deletes its \emph{departure set}
\begin{equation}\label{deletion-departure-set}
\mathcal D(v,a,u)=\{v\}\cup
\{w\in D_{v,a}\setminus\{v\}:w\prec_{v,a}u\}.
\end{equation}

\begin{definition}[Exact histories]\label{def:general-exact-history}
For $U\subseteq V$, finite or infinite, the one-site history $(v)$,
$v\in U$, is exact, with endpoint $v$ and deleted set $B((v))=\varnothing$.
If $h$ is exact with endpoint $v$ and residual $U_h=U\setminus B(h)$,
then $h\cdot(v,a,u)$ is exact whenever $A_{v,a}\subseteq U_h$ and
$u\in(D_{v,a}\cap U_h)\setminus\{v\}$. Its endpoint is $u$ and
its deleted set is $B(h)\cup\mathcal D(v,a,u)$.
Histories in $V$ are called \emph{ambient}.
\end{definition}

Histories from one root form its exact computation tree; its nodes are
\emph{occurrences}. Different options using the same child site give
different occurrences. At an occurrence $h$ with endpoint $v=v(h)$,
the update is
\begin{equation}\label{eq:general-exact-update}
\Phi^U_{\mathbf p,h}(x)=
\sum_{\substack{a\in\cA(v)\\A_{v,a}\subseteq U_h}}
c_{v,a}p_{\tau(v,a)}
\prod_{u\in(D_{v,a}\cap U_h)\setminus\{v\}}
(1-x_{h\cdot(v,a,u)})^{-1}.
\end{equation}
Omit $U$ for ambient histories, and use subscript $t$ for uniform
moduli. On finite $U$ each branch has at most $|U|-1$ moves, since
it deletes its endpoint at every step. Bottom-up evaluation computes
the exact ratios under the conditions below. On infinite trees we
instead ask for bounds satisfying the same inequalities.

\subsection{The finite exact criterion}
\label{sec:general-exactness}

A \emph{supersolution} on the exact trees of $U$ assigns $0\le x_h<1$
to all occurrences and satisfies
\begin{equation}\label{eq:general-exact-supersolution}
\Phi^U_{\mathbf p,h}(x)\le x_h.
\end{equation}

\begin{theorem}[Finite exact criterion]\label{thm:general-finite-criterion}
For finite $U$ and nonnegative moduli $\mathbf p$, the following are
equivalent:
\begin{enumerate}[label=\textup{(\roman*)}]
\item $Z_U(\mathbf z)\ne0$ whenever $|z_\tau|\le p_\tau$;
\item $P_W(\mathbf p)>0$ for every $W\subseteq U$;
\item the exact trees of $U$ from all roots have supersolutions
satisfying~\eqref{eq:general-exact-supersolution}.
\end{enumerate}
In this case bottom-up equality evaluation is the least supersolution,
and at an occurrence $h$ ending at $v$ equals
\begin{equation}\label{eq:general-exact-tree-ratio}
X_h=X_{U_h,v}(\mathbf p)
=1-\frac{P_{U_h}(\mathbf p)}{P_{U_h-v}(\mathbf p)},
\qquad 0\le X_h<1.
\end{equation}
\end{theorem}

\begin{proposition}[The negative diagonal is extremal]
\label{prop:general-finite-radius}
For every finite region $U$,
\begin{equation}\label{eq:general-finite-radius}
R_U=\inf\{t>0:P_U(t)=0\}
   =\inf\{|z|:Z_U(z\one)=0\},
\end{equation}
with empty infimum $+\infty$. This value is infinite exactly when
$Z_U\equiv1$. If finite, $P_U(R_U)=0$, and the closed uniform
polydisc of radius $t$ is zero-free exactly for $0\le t<R_U$.
\end{proposition}

\begin{corollary}[Restriction and relaxation monotonicity]
\label{cor:general-restriction-monotonicity}
If $W\subseteq U$, every exact-tree certificate for $U$ restricts to
one for $W$, and
\begin{equation}\label{eq:general-radius-monotonicity}
R_W\ge R_U.
\end{equation}
More generally, assign to each exact occurrence a variable of a possibly
larger recursion. If its row retains every exact option with the same
coefficient and label, and every factor occurrence with its multiplicity,
any supersolution in $[0,1)$ bounds the exact messages and certifies
the same closed polydisc. Extra options
and factors are allowed. When this comparison holds for the ambient
exact trees, the certificate applies simultaneously to all finite regions.
\end{corollary}

Appendix~\ref{app:exact-proofs} proves these statements. The important
comparison is the one already seen for independent sets: restriction
removes options and factors, while relaxation adds them. Positivity
bounds the complex losses by the same recursion. At the first negative
boundary, deletion gives $0\le P_S\le P_{S-v}$, which is why a zero
in a restriction also forces a zero in the full region.

\section{Finite memory and completeness}
\label{sec:memory-hierarchy}\label{sec:common-memory-completeness}

We apply the memory construction to the deletion representation. The
only change from independent sets is that an update can sum over several
options. The proof of convergence uses H\"older's inequality to pass the
geometric average through that sum.

\subsection{The memory hierarchy and finite presentations}

\begin{definition}[Memory-$q$ system]\label{def:general-memory}
For $q\ge0$, a state in $\mathcal S_q$ is an ambient exact history of
at most $q$ moves. Shorter histories are \emph{startup states}.
Write $v=v(s)$ and let $B_q(s)$ be the union of the retained departure
sets. An option is available when $A_{v,a}\cap B_q(s)=\varnothing$;
its factors are $D_{v,a}\setminus(\{v\}\cup B_q(s))$.
Test legality before forgetting. For each factor $u$, append $(v,a,u)$
and keep the last $q$ moves, or the whole shorter history, obtaining
$s\star_q(a,u)$. The update and its uniform threshold are
\begin{align}
(F_{q,\mathbf p}(x))_s
&=\sum_{\substack{a\in\cA(v)\\A_{v,a}\cap B_q(s)=\varnothing}}
c_{v,a}p_{\tau(v,a)}
\prod_{u\in D_{v,a}\setminus(\{v\}\cup B_q(s))}
(1-x_{s\star_q(a,u)})^{-1},\label{deletion-memory-update}\\
R_q(\mathcal R)
&=\sup\{t\ge0:F_{q,t}(x)\le x
               \text{ for some }x\in[0,1)^{\mathcal S_q}\},
\label{eq:general-memory-radius}
\end{align}
where $F_{q,t}$ denotes uniform moduli. Such an $x$ is a certificate.
\end{definition}

The appended history is exact and its retained suffix is again a state.
Every block of at most $q+1$ moves in a memory walk is exact. At $q=0$
only the endpoint remains, and every option and factor is available.

\begin{theorem}[Soundness and nesting]\label{thm:general-memory-soundness}
A memory certificate for $\mathbf p$ makes every finite $Z_U$ nonzero
throughout $|z_\tau|\le p_\tau$. For every $q\ge0$,
\begin{equation}\label{deletion-nesting}
R_q(\mathcal R)\le R_{q+1}(\mathcal R)\le R(\mathcal Z).
\end{equation}
\end{theorem}

Assign each exact occurrence the value of its retained state.
Forgetting only adds options and factors, so
Corollary~\ref{cor:general-restriction-monotonicity} proves soundness;
the same comparison lifts a certificate from $q$ to $q+1$.
For finite $V$, memory $q\ge|V|-1$ is exact. Infinite histories can
be unbounded, although a finite level may still attain $R$: the infinite
path has $R_1=R=1/4$ (Appendix~\ref{app:memory-proofs}).

A \emph{finite grouped presentation} assigns finitely many types to
states, with identical rows at states of the same type: every option
has the same coefficient $c_{v,a}p_{\tau(v,a)}$ and multiset of child
types. Options and repeated factors retain their multiplicities.
The update then has one variable per type. At uniform moduli this
condition is independent of $t>0$. The presentations are
\emph{effective} if, given $q$, an algorithm outputs all types,
startup types, and rows, including coefficients and child occurrences.

\begin{proposition}[Monotone iteration and finite presentations]
\label{prop:general-finite-presentation}\label{lem:finite-monotone-iteration}
\leavevmode
\begin{enumerate}[label=\textup{(\alph*)},leftmargin=*]
\item A certificate exists exactly when iteration
$x^{(0)}=0$, $x^{(n+1)}=F_{q,\mathbf p}(x^{(n)})$ converges in
$[0,1)^{\mathcal S_q}$. The limit is the least fixed point and lies
below every certificate.
\item A finite grouped presentation has a certificate exactly when
the full memory system has one.
\item If a group $\Gamma$ acts on sites, options, and labels,
preserving supports, coefficients, orders, and labels, and has
finitely many site orbits, every $\mathcal S_q$ has a finite grouped
presentation for $\Gamma$-invariant moduli
$p_{\gamma\tau}=p_\tau$, in particular for uniform moduli.
\end{enumerate}
\end{proposition}

Order preservation is a substantive condition
(Proposition~\ref{prop:invariant-local-orders}); finiteness does not
itself provide an algorithm generating the presentation.

\subsection{The canonical subcritical branch}

An exact branch $X=(X_h)$ is indexed by ambient exact histories,
with update $\Phi_{\nu,h}$ from~\eqref{eq:general-exact-update}.
We need exact messages uniformly below one, not just separately
below one at each history.

\begin{proposition}[Canonical exact branch]
\label{prop:canonical-exact-branch}
For $0<\nu<R$ there is a least exact branch $X^\nu$ satisfying
\begin{equation}\label{deletion-canonical-gap}
X_h^\nu=\Phi_{\nu,h}(X^\nu),\qquad
0\le X_h^\nu\le\nu/R<1
\end{equation}
for every ambient exact history $h$, with $\nu/\infty=0$.
It is invariant under symmetries preserving the representation.
If an option is available at $h$, then $X_h^\nu\ge c_*\nu$;
otherwise $X_h^\nu=0$.
\end{proposition}

Finite-depth evaluations with zero boundary increase to this branch.
The uniform bound follows from monotonicity of $X_{U,v}(t)/t$ below
$R_U$; Appendix~\ref{app:memory-proofs} proves both facts.

\subsection{Geometric suffix averaging}

For a state $s$, let $\sigma_j(s)$ retain its last $j$ moves, or the
whole shorter history, and put $Y_s^{(j)}=X^\nu_{\sigma_j(s)}$.
As in the introduction, one update consumes one step of history.
The following lemma turns that loss into an error independent of depth.

\begin{lemma}[Geometric suffix averaging]\label{lem:geometric-suffix-averaging}
Let $F:[0,1)^S\to[0,\infty)^S$ have rows
\[
F_s(x)=\sum_{a\in\mathcal A_s}t_{s,a}
\prod_{u\in C(s,a)}(1-x_u)^{-1},\qquad t_{s,a}>0,
\]
with finitely many options and factor occurrences per row. If $q\ge1$, $0\le b<1$,
and $Y^{(0)},\ldots,Y^{(q)}\in[0,b]^S$ satisfy
$F(Y^{(j)})\le Y^{(j-1)}$ for $1\le j\le q$, then
\begin{equation}\label{eq:geometric-suffix-average}
\bar x_s=1-\left(\prod_{j=1}^q(1-Y_s^{(j)})\right)^{1/q}
\end{equation}
lies in $[0,b]^S$ and satisfies
\begin{equation}\label{eq:geometric-suffix-telescope}
F_s(\bar x)\le\bar x_s+\frac{Y_s^{(0)}-Y_s^{(q)}}q
\le\bar x_s+\frac1q.
\end{equation}
\end{lemma}
\begin{proof}
The residuals lie in $[1-b,1]$, so $0\le\bar x\le b$.
For a nonzero row put
$T_{a,j}=t_{s,a}\prod_{u\in C(s,a)}(1-Y_u^{(j)})^{-1}$.
H\"older's inequality, the hypothesis, and AM--GM give
\begin{align*}
F_s(\bar x)
&=\sum_a\left(\prod_{j=1}^qT_{a,j}\right)^{1/q}
\le\prod_{j=1}^q\left(\sum_aT_{a,j}\right)^{1/q}\\
&\le\left(\prod_{j=0}^{q-1}Y_s^{(j)}\right)^{1/q}
\le\frac1q\sum_{j=0}^{q-1}Y_s^{(j)}.
\end{align*}
The last bound also holds for zero rows. Applying AM--GM to the
residuals gives $1-\bar x_s\le q^{-1}\sum_{j=1}^q(1-Y_s^{(j)})$.
Adding cancels every intermediate suffix value, leaving
$F_s(\bar x)+1-\bar x_s\le1+(Y_s^{(0)}-Y_s^{(q)})/q$.
\end{proof}

\begin{lemma}[Suffix comparison]\label{lem:reciprocal-map-convexity}
\label{lem:suffix-comparison}
For $0<\nu<R$, the vectors $Y_s^{(j)}=X^\nu_{\sigma_j(s)}$ satisfy
$F_{q,\nu}(Y^{(j)})\le Y^{(j-1)}$ for $1\le j\le q$.
\end{lemma}
The suffix $\sigma_{j-1}(s)$ deletes no more than $s$, so its exact
row retains all options and factors of the memory row. The children
match because
$\sigma_j(s\star_q(a,u))=\sigma_{j-1}(s)\cdot(v,a,u)$.
This includes startup states; see Appendix~\ref{app:memory-proofs}.

\begin{theorem}[Completeness of finite memory]\label{deletion-completeness}
For every positive local deletion representation $\mathcal R$ of
$\mathcal Z$, $R_q(\mathcal R)\uparrow R(\mathcal Z)$.
If the family is nonconstant (equivalently, some option exists), then
$R\le1/c_*$ and for $q\ge1$,
\begin{equation}\label{deletion-rate}
\max\left\{0,R-\frac{1}{c_*q}\right\}\le R_q(\mathcal R)\le R.
\end{equation}
\end{theorem}
\begin{proof}[Proof sketch]
An option in its activation region gives a deletion ratio at least
$c_*t$ for $0<t<R$, so $R\le1/c_*$.
If $R\le1/(c_*q)$ the lower bound is trivial. Otherwise fix
$0<\lambda<R-1/(c_*q)$ and choose $\nu$ with
$\lambda+1/(c_*q)<\nu<R$.
The canonical suffix vectors lie in $[0,\nu/R]$, and the preceding
two lemmas give $F_{q,\nu}(\bar x)\le\bar x+1/q$.
Every nonzero row is at least $c_*\nu$, so linearity in the activity
gives
\[
F_{q,\lambda}(\bar x)_s
=F_{q,\nu}(\bar x)_s-
 \frac{\nu-\lambda}{\nu}F_{q,\nu}(\bar x)_s
\le\bar x_s+\frac1q-c_*(\nu-\lambda)\le\bar x_s.
\]
Zero rows satisfy the same inequality. Thus every
$\lambda<R-1/(c_*q)$ is certified; soundness and nesting finish the
proof. With no options every polynomial is one and every radius is
infinite.
\end{proof}

\begin{corollary}[Additive and relative error]\label{cor:general-memory-error}
For a nonconstant family and $q\ge1$,
\begin{equation}\label{eq:general-memory-additive-rate}
0\le R-R_q\le\frac{1}{c_*q}.
\end{equation}
For $R>0$, the relative error is at most $1/(c_*Rq)$.
\end{corollary}

For completeness we record the quantitative refinement; its proof is
not needed for the convergence argument above. The weighted averaging
argument is in Appendix~\ref{sec:general-quadratic-refinement}, and
the cycle calculation is in Appendix~\ref{app:memory-proofs}.

\begin{theorem}[Quadratic completeness]\label{thm:quadratic}
For a nonconstant family and $q\ge1$, put
$d_q=2(1-\cos(\pi/(q+1)))$. Then
\begin{align}
0\le R-R_q&\le \frac{d_q}{c_*}\le\frac{\pi^2}{c_*(q+1)^2},\label{eq:additive}\\
0\le1-\frac{R_q}{R}&\le\frac{\pi^2}{c_*R(q+1)^2}.\label{eq:relative}
\end{align}
The same bounds hold for every finite grouped presentation.
\end{theorem}

\begin{proposition}[The order of the rate]\label{prop:cycle-rate}
For independent sets on $C_n$, $n\ge4$, with any local orders,
$R=1/(4\cos^2(\pi/(2n)))$ and $R_q=1/4$ for $1\le q\le n-3$.
At $q=n-3$,
\begin{equation}\label{eq:cycle-rate}
R_q=R\cos^2\frac{\pi}{2(q+3)},\qquad
R-R_q=\frac14\tan^2\frac{\pi}{2(q+3)}
\ge\frac{\pi^2}{16(q+3)^2}.
\end{equation}
Matchings on $C_n$ have the same $R$ and $R_q=1/4$ for
$1\le q\le n-2$. Thus the order $q^{-2}$ cannot be improved uniformly
over graphs; this does not give a matching lower bound on any fixed lattice.
\end{proposition}

\section{Computing and certifying the threshold}
\label{sec:effectivity}

For an effectively described lattice, there is a simple reason why
completeness gives a terminating computation. Search over rational
memory certificates to obtain lower bounds, and over finite regions
to obtain upper bounds. Each certificate is verified by rational
arithmetic; the first negative zero on a finite region can be enclosed
by exact real-root isolation. Completeness and the existence of rational
witnesses at strictly subcritical activities
(Corollary~\ref{prop:general-rational-witness}) make the lower bounds
approach $\lambda_c$. The infimum in~\eqref{eq:intro-question} makes
the upper bounds approach it. Run both searches and stop when the
verified gap is at most the requested accuracy. No convergence rate is
needed for this termination argument.

The explicit rate gives an alternative algorithm with a running-time
bound: enclose $R_q$ using a finite search at one chosen memory level,
and add the bound on $R-R_q$ to its upper endpoint.
Appendix~\ref{app:compute-radius} proves the finite-search guarantee,
including its stopping rule and exact arithmetic costs. The following
statement uses the sharper rate; the simple bound gives the same
computability conclusion with a larger required memory.

\begin{theorem}[Computing the uniform radius]\label{thm:compute-radius}
Let $\mathcal R$ have rational coefficients, a known positive rational
lower bound $c_*$ on them, and effective finite presentations. At memory
$q$, let $N_q$ be the number of states, $M\ge2$ bound the number of
listed entries per row (option headers and factor occurrences), $H_q$
bound the coefficient bit length, and $T(q)$ be the generation time.
Given rational $0<\varepsilon\le1/c_*$, choose
\[
q=\left\lceil\pi\sqrt{\frac{2}{c_*\varepsilon}}\right\rceil.
\]
If $\mathcal Z$ is nonconstant, an algorithm outputs rational
$\ell\le R(\mathcal Z)\le u$ with $u-\ell\le\varepsilon$ and a
rational memory-$q$ certificate at $\ell$. Its bit complexity is
$T(q)$ plus a polynomial in $N_q,M,H_q,1/\varepsilon,1/c_*$ and
the input bit lengths. For $k$ site orbits under symmetries preserving
all local data, $N_q\le kM^{q+1}$. With bounded local data and
presentations generated in time polynomial in their size, the time is
\[
\operatorname{poly}(k,1/\varepsilon,1/c_*)\,
M^{O(1/\sqrt{c_*\varepsilon})}.
\]
\end{theorem}

\begin{corollary}[Finite graphs and fixed lattices]\label{cor:finite-graph-algorithm}
For an $n$-vertex graph, $n\ge1$, of maximum degree $\Delta$ and rational
$0<\varepsilon\le1$, the uniform Shearer threshold can be enclosed
to additive accuracy $\varepsilon$ in time
\[
\operatorname{poly}(n,1/\varepsilon)
(\Delta+1)^{O(\varepsilon^{-1/2})},
\]
with a certificate at the lower endpoint. For any fixed lattice given
by a finite translation cell, finite neighbor lists, and
translation-invariant orders, the time is $\exp(O(\varepsilon^{-1/2}))$.
\end{corollary}
For finite graphs enumerate histories from every vertex; for a lattice,
from representatives of its finitely many vertex types, translating
the first vertex back to its representative. Include all shorter
startup histories. These constructions have $c_*=1$ and take time
polynomial in the system size. Edgeless finite graphs have threshold
one and can be handled directly.

The worst-case algorithm is not a claim of practical feasibility at
high accuracy. The lattice computations in
Appendix~\ref{app:lattice-reproducibility} verify lower bounds at
selected activities; they do not run the full enclosure algorithm.
In particular, closeness to a non-rigorous estimate does not certify
an approximation error. Below we give membership testing away from the 
boundary (Theorem~\ref{thm:general-approximation}); 
Appendix~\ref{app:algorithmic-proofs}
gives the interpolation consequences (Corollary~\ref{cor:deletion-bigcp}).

\begin{theorem}[Testing membership in the exact disk]
		\label{thm:general-approximation}
		Assume the hypotheses of Theorem~\ref{thm:compute-radius}, and let $z$ be
		a complex rational with $|z|\ne R(\mathcal Z)$. There is a deterministic
		algorithm that terminates with exactly one of the following:
		\begin{enumerate}[label=\textup{(\roman*)}]
			\item a rational $t$ and a positive rational strict memory certificate
			with $|z|<t<R(\mathcal Z)$;
			\item a rational $U$ such that $R(\mathcal Z)\le U<|z|$.
		\end{enumerate}
		Writing $\delta=\bigl||z|-R(\mathcal Z)\bigr|$, the algorithm uses
		$O(1+\log(1+1/(c_*\delta)))$ calls to
		Theorem~\ref{thm:compute-radius}. No call requests an accuracy smaller
		than $\min\{1/c_*,\delta/4\}$, so its bit complexity is obtained from
		that theorem by substituting an accuracy of order
		$\min\{1/c_*,\delta\}$. The polynomial factor also includes the binary encoding length of $z$.
Thus the bounds of Theorem~\ref{thm:compute-radius} and
Corollary~\ref{cor:finite-graph-algorithm} apply at this accuracy,
with the additional logarithmic factor absorbed.
    \end{theorem}
    
	\begin{proof}[Proof]
		For $i=0,1,\ldots$, call
		Theorem~\ref{thm:compute-radius} with
		$\varepsilon_i=2^{-i}/c_*$, obtaining
		$L_i\le R\le U_i$ and a rational certificate at~$L_i$. Compare the
		rational numbers $L_i^2,U_i^2$ with
		$|z|^2=(\operatorname{Re}z)^2+(\operatorname{Im}z)^2$, and stop when
		either $|z|<L_i$ or $U_i<|z|$. The promise $|z|\ne R$ guarantees that
		this happens once $\varepsilon_i<\delta/2$. For the first such index,
		either $i=0$ or $\varepsilon_i\ge\delta/4$, which gives the stated
		call and accuracy bounds.
		
		In the first case, exact bisection using the rational comparison
		$t^2\gtrless |z|^2$ produces a rational $t$ with $|z|<t<L_i$. The certificate
		at~$L_i$ has strict positive slack at activity~$t$ in every nonzero row;
		perturb any zero-row coordinates by a sufficiently small positive rational
		amount, exactly as in Corollary~\ref{prop:general-rational-witness}. This
		produces the strict certificate in~\textup{(i)}. In the second case,
		$U_i$ is the required witness for~\textup{(ii)}.
	\end{proof}

	If, in addition, $\mathcal Z=(p(G[U],\cdot))_{U\Subset V(G)}$ for a
	bounded-degree graph~$G$ and a multiplicative graph polynomial~$p$ that is
	an effective BIGCP (Definition~\ref{def:algorithmic-bigcp}),
	case~\textup{(i)} supplies exactly the certified zero-free disk required by
	the deterministic approximation theorem of Patel and
	Regts~\cite{patel-regts}. Thus their FPTAS applies to $p(G[U],z)$ for every
	finite $U$; no new interpolation algorithm is claimed here.

\clearpage

	\appendix

	\addtocontents{toc}{\protect\setcounter{tocdepth}{1}}
	
	% ===== APPENDIX: app_exact.tex =====
	\section{Proofs for exact deletion criteria}
	\label{app:exact-proofs}
	
	This appendix proves the results of Section~\ref{sec:deletion-class}
	and the relation to polymer gases. Fix a finite region $U$ and
	nonnegative moduli $\mathbf p$, and suppress the superscript $U$ in
	$\Phi^U_{\mathbf p,h}$. Empty products and rows without options retain
	their meanings from Section~\ref{sec:deletion-class}.
	
	We first record how exact computations behave under restriction. If
	$W\subseteq U$, an exact history in $W$ is also exact in $U$, with the
	same move tags, and its residuals satisfy
	\begin{equation}\label{eq:general-residual-restriction}
		W_h=W\cap U_h.
	\end{equation}
	Indeed, the ambient departure sets in
	\eqref{deletion-departure-set} are fixed, and intersection with $W$
	commutes with taking their union. Every option available in $W_h$ is
	available in $U_h$. Its factor list in $W_h$ is the restriction of its
	factor list in $U_h$, in the same order. Thus the smaller computation is
	obtained by removing options and factor occurrences. The same comparison
	holds below any exact history, with its residual in place of $U$.
	Since reciprocal factors are at least one on $[0,1)$, these removals can
	only decrease an update.
	
	\begin{lemma}[Complex majorization]\label{lem:general-complex-majorization}
		Suppose that the exact trees of $U$ from all roots have supersolutions
		satisfying \eqref{eq:general-exact-supersolution}. Then
		$Z_W(\mathbf z)\ne0$ for every $W\subseteq U$ and every
		$|z_\tau|\le p_\tau$. More precisely, if $h$ is an occurrence in one of
		these trees, with endpoint $v$ and residual $U_h$, then
		\begin{equation}\label{eq:general-complex-loss-bound}
			\left|1-\frac{Z_W(\mathbf z)}{Z_{W-v}(\mathbf z)}\right|
			\le x_h<1
			\qquad(v\in W\subseteq U_h).
		\end{equation}
	\end{lemma}
	\begin{proof}
		We induct on $|W|$, simultaneously over all such occurrences and all
		$W\subseteq U$. The empty polynomial is $1$. Assume that every smaller
		polynomial is nonzero in the stated polydisc. In particular, all
		denominators needed for the root-deletion identity at $(W,v)$ are
		nonzero, including $Z_{W-v}$.
		
		For each option $a$ available in $W$, list its surviving factors as
		$u_1,\ldots,u_k$ and put
		$W_i=W-\{v,u_1,\ldots,u_{i-1}\}$. Let $h_i$ be the child of $h$ with
		tag $(v,a,u_i)$. Equation~\eqref{eq:general-residual-restriction} gives
		$W_i\subseteq U_{h_i}$. The induction hypothesis therefore bounds the
		complex loss at $(W_i,u_i)$ by $x_{h_i}$. Telescoping the ratios in the
		deletion identity gives
		\[
		\left|1-\frac{Z_W(\mathbf z)}{Z_{W-v}(\mathbf z)}\right|
		\le
		\sum_{a:A_{v,a}\subseteq W}
		c_{v,a}p_{\tau(v,a)}
		\prod_{i=1}^{k(a)}(1-x_{h_i})^{-1}
		\le \Phi_{\mathbf p,h}(x)
		\le x_h<1.
		\]
		The middle inequality adds the missing options and factors of the row at
		$h$. It remains valid for empty products and zero source coefficients
		$p_\tau$. Since $Z_{W-v}\ne0$, the bound also proves $Z_W\ne0$.
		Every nonempty $W\subseteq U$ is covered by taking a root $v\in W$ and
		the one-site history $(v)$ in the exact tree of $U$.
	\end{proof}
	
	\subsection{The finite exact criterion}
	
	\begin{proof}[Proof of Theorem~\ref{thm:general-finite-criterion}]
		For (i)$\Rightarrow$(ii), suppose that some $P_W(\mathbf p)$ is
		nonpositive. All the finitely many real polynomials
		$P_S(s\mathbf p)$, $S\subseteq U$, equal $1$ at $s=0$. There is a
		first $s_*\in(0,1]$ at which one of them is zero. At this point every
		$P_S(s_*\mathbf p)$ is nonnegative. The deletion identity then gives,
		for $v\in S$,
		\begin{equation}\label{eq:general-first-boundary}
			0\le P_S(s_*\mathbf p)
			=P_{S-v}(s_*\mathbf p)
			-s_*\sum_{a:A_{v,a}\subseteq S}
			c_{v,a}p_{\tau(v,a)}P_{S\setminus D_{v,a}}(s_*\mathbf p)
			\le P_{S-v}(s_*\mathbf p).
		\end{equation}
		Choose $W$ with $P_W(s_*\mathbf p)=0$ and delete the sites of $U\setminus W$
		one at a time. It follows that
		$0\le P_U(s_*\mathbf p)\le P_W(s_*\mathbf p)=0$.
		Thus $Z_U(-s_*\mathbf p)=0$ inside the closed polydisc, contradicting (i).
		No additional case distinction is needed.
		
		For (ii)$\Rightarrow$(iii), the deletion identity expresses
		$X_{W,v}(\mathbf p)$ as a sum of nonnegative terms with positive
		denominator. Hence $X_{W,v}\ge0$, while
		$1-X_{W,v}=P_W/P_{W-v}>0$. The telescoping identity
		\eqref{deletion-exact-recursion} gives equality at every exact occurrence,
		and proves \eqref{eq:general-exact-tree-ratio}.
		The implication (iii)$\Rightarrow$(i) is
		Lemma~\ref{lem:general-complex-majorization}. Finally, the exact trees are
		finite. Upward induction, using monotonicity of every row, shows that
		their equality evaluations are bounded by any supersolution.
	\end{proof}
	
	The criterion concerns the single polynomial $Z_U$, although positivity
	refers to all restrictions. The first-boundary argument establishes this
	hereditary property without assuming that setting variables to zero
	produces the restrictions.
	
	\subsection{Negative extremality and monotonicity}
	
	\begin{proof}[Proof of Proposition~\ref{prop:general-finite-radius}]
		Let $r$ be the first positive zero among all the polynomials $P_W(t)$,
		$W\subseteq U$, or $+\infty$ if none has such a zero. For $0\le t<r$,
		all these polynomials are positive, so Theorem~\ref{thm:general-finite-criterion}
		gives zero-freeness in the closed polydisc of radius $t$. If $r<\infty$,
		every $P_W(r)$ is nonnegative. The same deletion comparison as in
		\eqref{eq:general-first-boundary} propagates a residual zero to $P_U(r)=0$.
		Consequently $R_U=r$, and $-r$ is a diagonal zero of least modulus.
		
		If $r=+\infty$, the theorem gives zero-freeness in every finite polydisc.
		The deletion identity gives nonnegative coefficients by induction on
		$|U|$. Thus, if $Z_U$ were nonconstant, its diagonal specialization would
		be a nonconstant univariate polynomial and would have a complex zero,
		a contradiction. Conversely, $Z_U\equiv1$ is zero-free everywhere.
		These observations also give the assertions about the endpoint.
	\end{proof}
	
	\begin{proof}[Proof of Corollary~\ref{cor:general-restriction-monotonicity}]
		Pull back the messages along the embedding and remove the extra options
		and factors. Every reciprocal factor is at least one, so the exact
		supersolution inequalities remain valid. Apply
		Theorem~\ref{thm:general-finite-criterion}.
		For restriction, the required embedding is
		\eqref{eq:general-residual-restriction}; applying it at every $t<R_U$
		gives \eqref{eq:general-radius-monotonicity}. In an ambient computation,
		each finite restriction embeds by the same argument, and only its finite
		exact trees are needed.
	\end{proof}
	
	\subsection{Hard-core polymer gases}
	\label{app:polymer-gases}
	
	A hard-core polymer gas~\cite{gruber-kunz,kotecky-preiss} on~$V$ is a
	countable set $\Pi$ of polymers. Each polymer~$\gamma$ has a finite
	nonempty support $S_\gamma\subseteq V$, a finite exclusion set
	$E_\gamma\supseteq S_\gamma$, a coefficient $c_\gamma>0$, and a label
	$\tau(\gamma)\in T$, with $\inf_\gamma c_\gamma>0$. Every site lies in
	finitely many supports. Polymers $\gamma,\gamma'$ are incompatible when
	$S_{\gamma'}\cap E_\gamma\ne\varnothing$, and we assume that this relation
	is symmetric:
	\begin{equation}\label{eq:polymer-symmetry}
		S_{\gamma'}\cap E_\gamma\ne\varnothing
		\iff
		S_\gamma\cap E_{\gamma'}\ne\varnothing.
	\end{equation}
	For $U\Subset V$, let $\Pi(U)$ consist of the polymers with
	$S_\gamma\subseteq U$, and let
	\begin{equation}\label{eq:polymer-partition-function}
		Z_U(\mathbf z)=\sum_{\Gamma}\prod_{\gamma\in\Gamma}c_\gamma z_{\tau(\gamma)}
	\end{equation}
	sum over the sets $\Gamma\subseteq\Pi(U)$ of pairwise compatible polymers,
	that is, over the independent sets of the incompatibility graph
	on~$\Pi(U)$.
	
	\begin{proposition}[Polymer gases are deletion representations]
		\label{prop:polymer-representation}
		Give each site $v$ one option for every polymer $\gamma$ with
		$v\in S_\gamma$, with $A_{v,\gamma}=S_\gamma$, $D_{v,\gamma}=E_\gamma$,
		$c_{v,\gamma}=c_\gamma$, $\tau(v,\gamma)=\tau(\gamma)$, and any total order
		on $E_\gamma\setminus\{v\}$. This is a positive local deletion
		representation of~\eqref{eq:polymer-partition-function}.
	\end{proposition}
	
	\begin{proof}
		Split the compatible families in $\Pi(U)$ by the polymer covering~$v$,
		if any; it is unique, since $v\in S_\gamma\subseteq E_\gamma$. By
		\eqref{eq:polymer-symmetry}, a polymer is compatible with~$\gamma$ exactly
		when its support avoids $E_\gamma$. Removing $\gamma$ is therefore a
		bijection onto the compatible families in $\Pi(U\setminus E_\gamma)$. The
		families without such a polymer are those in $\Pi(U\setminus\{v\})$.
	\end{proof}
	
	The examples of Section~\ref{sec:intro} are polymer gases with
	$S_\gamma=A$ and $E_\gamma=D$. One could also apply our results to the
	weighted independence polynomials of the incompatibility graph. The resulting uniform radius is the same: every finite polymer
	collection lies in the incompatibility graph of the polymers available
	on some finite union of supports, and the zero-free radius is monotone
	under induced subgraphs
	(Corollary~\ref{cor:general-restriction-monotonicity}). The histories
	nevertheless walk on polymers rather than sites, so the memory systems
	differ.
	
	\subsection{Every family is an abstract polymer model}
	\label{app:abstract-polymer}
	
	Fix a total order $\prec$ of $V$ in which every site has finitely many
	predecessors; one exists because $V$ is countable. This auxiliary order is used only to choose the least site of an activation support; the proof below does not use any order $\prec_{v,a}$ on a deletion support. Call an option $(v,a)$
	\emph{rooted} if $v$ is the $\prec$-least site of $A_{v,a}$, and let
	$\Pi_\prec$ be the set of rooted options. For $o=(v,a)\in\Pi_\prec$ write
	$r(o)=v$, $S_o=A_{v,a}$, $D_o=D_{v,a}$, $c_o=c_{v,a}$, and
	$\tau(o)=\tau(v,a)$. Call distinct $o,o'\in\Pi_\prec$ \emph{incompatible}
	if $r(o)=r(o')$, or if $r(o)\prec r(o')$ and
	$S_{o'}\cap D_o\ne\varnothing$, or if $r(o')\prec r(o)$ and
	$S_o\cap D_{o'}\ne\varnothing$. For $U\Subset V$, let $\Pi_\prec(U)$
	consist of the rooted options with $S_o\subseteq U$; it is finite, since
	its roots lie in~$U$.
	
	\begin{theorem}[Every family is an abstract polymer model]
		\label{thm:abstract-polymer}
		For every $U\Subset V$,
		\begin{equation}\label{eq:abstract-polymer-expansion}
			Z_U(\mathbf z)=\sum_{\Gamma}\prod_{o\in\Gamma}c_oz_{\tau(o)},
		\end{equation}
		summed over the sets $\Gamma\subseteq\Pi_\prec(U)$ of pairwise compatible
		rooted options. Thus $Z_U$ is the multivariate independence polynomial of
		the incompatibility graph on $\Pi_\prec(U)$, evaluated at the weights
		$c_oz_{\tau(o)}$. Compatible rooted options have disjoint activation
		supports, and every site lies in the activation supports of finitely
		many rooted options.
	\end{theorem}
	
	\begin{proof}
		Induct on $|U|$; the case $U=\varnothing$ is immediate. Let $v$ be the
		$\prec$-least site of $U$ and apply the deletion identity at~$v$. A rooted
		option $o\in\Pi_\prec(U)$ with $v\in S_o$ has $r(o)=v$, because
		$v\in S_o\subseteq U$ and $v$ is least in~$U$. Conversely, every option
		$(v,a)$ available in $U$ is rooted, for the same reason. Hence the rooted
		options in $\Pi_\prec(U)$ covering $v$ are exactly the options at $v$
		available in~$U$, and since they share the root $v$, a compatible set
		contains at most one of them.
		
		The compatible sets containing none of them are the compatible subsets of
		$\Pi_\prec(U-v)$. A compatible set containing $o=(v,a)$ consists of $o$
		and a compatible set of rooted options $o'$ with $r(o')\in U-v$, so
		$v\prec r(o')$. For these, compatibility with $o$ means
		$S_{o'}\cap D_o=\varnothing$, that is, $o'\in\Pi_\prec(U\setminus D_o)$;
		conversely, every element of $\Pi_\prec(U\setminus D_o)$ has its root in
		$U-v$, because $v\in D_o$. Being rooted does not depend on $U$, so the
		induction hypothesis for $U-v$ and for $U\setminus D_{v,a}$ turns the
		deletion identity into~\eqref{eq:abstract-polymer-expansion}.
		
		If $S_o\cap S_{o'}\ne\varnothing$ and, say, $r(o)\preceq r(o')$, then
		either the roots agree or $S_{o'}\cap D_o\supseteq S_{o'}\cap S_o\ne
		\varnothing$; in both cases $o$ and $o'$ are incompatible. A site $w$
		lies only in activation supports of rooted options with $r(o)\preceq w$.
		There are finitely many such roots, each with finitely many options.
	\end{proof}
	
	The proof uses the deletion identity only at the least site of each
	region. The order $\prec$ is a choice: different orders give different
	incompatibility graphs with the same polynomials.
	
	Say that $\mathcal R$ has \emph{separating labels} if options with the
	same label have the same activation support, and distinct options at the
	same site have distinct labels. The representations of independent sets,
	matchings, hypergraph matchings, induced matchings, and clique packings
	with one label for each clique have separating labels, and so does the
	representation of Proposition~\ref{prop:polymer-representation} when the
	polymers have distinct labels.
	
	\begin{theorem}[Separating labels]\label{thm:separating-labels}
		If $\mathcal R$ has separating labels, then for all distinct
		$o,o'\in\Pi_\prec$,
		\begin{equation}\label{eq:separating-symmetry}
			S_{o'}\cap D_o\ne\varnothing\iff S_o\cap D_{o'}\ne\varnothing,
		\end{equation}
		and $o,o'$ are incompatible exactly when these sets are nonempty. Hence
		$\mathcal Z$ is the hard-core polymer gas with polymers $\Pi_\prec$,
		supports $S_o$, exclusion sets $E_o=D_o$, coefficients $c_o$, and labels
		$\tau(o)$, which are distinct. Conversely, every hard-core polymer gas with
		distinct labels has a representation with separating labels, given by
		Proposition~\ref{prop:polymer-representation}. Thus the families with
		separating-label representations are exactly the hard-core polymer gases
		with distinct labels.
	\end{theorem}
	
	\begin{proof}
		First, a label $\tau$ is carried by at most one element of $\Pi_\prec$:
		all options with label $\tau$ have the same activation support $S$, a
		rooted one sits at the least site of~$S$, and distinct options there have
		distinct labels.
		
		If $r(o)=r(o')$, both sets in~\eqref{eq:separating-symmetry} contain the
		common root. If $S_o\cap S_{o'}\ne\varnothing$, both contain this
		intersection, since $S\subseteq D$. Otherwise suppose, by symmetry, that
		$r(o')\prec r(o)=:r$ and $S_o\cap S_{o'}=\varnothing$, and put
		$U=S_o\cup S_{o'}$. The supports differ, so the labels $\tau(o)$ and
		$\tau(o')$ differ. We compute the coefficient of $z_{\tau(o)}z_{\tau(o')}$
		in $Z_U$ in two ways.
		
		By Theorem~\ref{thm:abstract-polymer} and the uniqueness of labels, only
		$\Gamma=\{o,o'\}$ can produce this monomial. Since $r(o')\prec r(o)$, the
		coefficient is $c_oc_{o'}$ if $S_o\cap D_{o'}=\varnothing$, and zero
		otherwise.
		
		Now apply the deletion identity at $r$, which need not be the least site
		of~$U$. The term $Z_{U-r}$ involves only the labels of elements of
		$\Pi_\prec(U-r)$ by Theorem~\ref{thm:abstract-polymer}, and $o$, the only
		element with label $\tau(o)$, is not among them because $r\in S_o$. A
		term of an option at $r$ whose label is neither $\tau(o)$ nor $\tau(o')$
		cannot produce the monomial. An option at $r$ with label $\tau(o')$ would
		have activation support $S_{o'}$, which does not contain~$r$; so there is
		none. The only option at $r$ with label $\tau(o)$ is $o$ itself. By
		Theorem~\ref{thm:abstract-polymer} applied to $U\setminus D_o$, the
		coefficient of $z_{\tau(o')}$ in $Z_{U\setminus D_o}$ is $c_{o'}$ if
		$S_{o'}\cap D_o=\varnothing$, and zero otherwise. So the coefficient is
		$c_oc_{o'}$ if $S_{o'}\cap D_o=\varnothing$, and zero otherwise.
		
		Comparing the two computations proves~\eqref{eq:separating-symmetry}.
		The incompatibility relation of Theorem~\ref{thm:abstract-polymer} is
		therefore $S_{o'}\cap D_o\ne\varnothing$, a symmetric relation, and with
		$E_o=D_o\supseteq S_o$ the data form a hard-core polymer gas: its
		coefficients are at least $c_*$, and every site lies in finitely many
		supports by Theorem~\ref{thm:abstract-polymer}, which also shows that
		its partition functions are the $Z_U$. The converse is
		Proposition~\ref{prop:polymer-representation}: when the polymers have
		distinct labels, options with the same label come from the same polymer
		and share its support, and distinct options at a site come from distinct
		polymers.
	\end{proof}
	
	Without separating labels the class is strictly larger than the hard-core
	polymer gases on the sites.
	
	\begin{proposition}[A family that is not a hard-core polymer gas]
		\label{prop:polymer-counterexample}
		Let $V=\{1,2\}$ with a single label, and give each site $i$ two options,
		both with coefficient one and activation support $\{i\}$, one with
		deletion support $\{i\}$ and one with deletion support $\{1,2\}$. This is a
		positive local deletion representation of
		\[
		Z_{\{1\}}=Z_{\{2\}}=1+2z,\qquad Z_{\{1,2\}}=1+4z+2z^2,
		\]
		and no hard-core polymer gas on $V$ has these polynomials.
	\end{proposition}
	
	\begin{proof}
		At either root, $Z_{\{1,2\}}=(1+2z)+z(1+2z)+z=1+4z+2z^2$, and the
		one-site identities are immediate. Suppose that a hard-core polymer gas on
		$V$ has these polynomials. Comparing linear coefficients, the polymers
		supported on $\{1\}$ have total weight two, as do those supported on
		$\{2\}$, and there is no polymer with support $\{1,2\}$. A polymer with
		support $\{1\}$ and exclusion set $\{1\}$ and a polymer with support
		$\{2\}$ and exclusion set $\{1,2\}$ would violate the symmetry
		\eqref{eq:polymer-symmetry}, and so would the same pair with the sites
		exchanged. Since polymers with both supports exist, either all of them
		have singleton exclusion sets, and the coefficient of $z^2$ in
		$Z_{\{1,2\}}$ is $2\cdot2=4$, or none has, and that coefficient is zero.
		Neither equals two.
	\end{proof}
	
	For either order of the sites, Theorem~\ref{thm:abstract-polymer}
	describes this family by four one-site polymers: at the first site, one
	compatible and one incompatible with both polymers at the second site.
	Indeed, $Z_{\{1,2\}}=1+2z+2z+2z^2$, where $2z^2$ counts the two
	compatible pairs.
	
	% ===== APPENDIX: app_memory.tex =====
	\section{Supporting proofs for finite memory}
	\label{app:memory-proofs}
	
	This appendix proves the results of Section~\ref{sec:memory-hierarchy}:
	soundness, finite presentations, the canonical exact branch, completeness,
	the error bounds, and the cycle examples.
	
	\subsection{Soundness and nesting}
	
	\begin{proof}[Proof of Theorem~\ref{thm:general-memory-soundness}]
		Let $x$ be a memory-$q$ certificate for $\mathbf p$, and let $U$ be a
		finite region. For an exact history $h$ in $U$, let $\pi(h)$ consist of
		its last $q$ moves, or of all of them if $h$ is shorter. It is an ambient
		exact history: $h$ is exact in $V$, and before each of its moves the
		suffix has deleted only part of what $h$ has deleted. Put
		$y_h=x_{\pi(h)}$. Since $B(\pi(h))\subseteq B(h)$, every option
		available at $h$ in $U$ is available at $\pi(h)$, and each of its factors
		at $h$ is a factor at $\pi(h)$; the memory row may contain further
		options and factors. Taking the last $q$ moves commutes with appending a
		move, so $\pi(h\cdot(v,a,u))=\pi(h)\star_q(a,u)$. Extra summands are
		nonnegative and extra factors are at least one, hence
		\[
		\Phi^U_{\mathbf p,h}(y)\le(F_{q,\mathbf p}(x))_{\pi(h)}\le x_{\pi(h)}=y_h .
		\]
		Thus $y$ is a supersolution on the exact trees of $U$, and
		Theorem~\ref{thm:general-finite-criterion} gives the asserted
		nonvanishing. The comparison keeps every occurrence, including empty
		products and children with the same memory state.
		
		For nesting, put $x'_s=x_{\sigma_q(s)}$ for $s\in\mathcal S_{q+1}$, where
		$\sigma_q(s)$ consists of the last $q$ moves of~$s$. Again
		$B(\sigma_q(s))\subseteq B(s)$ and
		$\sigma_q(s\star_{q+1}(a,u))=\sigma_q(s)\star_q(a,u)$, so the same
		comparison gives $F_{q+1,\mathbf p}(x')\le x'$. Hence
		$R_q\le R_{q+1}$, and soundness gives $R_{q+1}\le R$.
	\end{proof}
	
	\subsection{Monotone iteration and finite presentations}
	
	\begin{proof}[Proof of Proposition~\ref{prop:general-finite-presentation}]
		Write $F=F_{q,\mathbf p}$. Each coordinate of $F$ is a finite sum of
		finite products, because $\cA(v)$ and the deletion supports are finite;
		it is continuous and increasing on $[0,1)^{\mathcal S_q}$.
		
		(a) Let $x$ be a certificate.
		We prove simultaneously that $x^{(n)}\le x^{(n+1)}$ and
		$x^{(n)}\le x$ for every $n\ge0$. For $n=0$, these are
		$0\le F(0)=x^{(1)}$ and $0\le x$. For $n\ge1$, if
		$x^{(n-1)}\le x^{(n)}$ and $x^{(n-1)}\le x$, then monotonicity gives
		\[
		 x^{(n)}=F(x^{(n-1)})\le F(x^{(n)})=x^{(n+1)},
		 \qquad
		 x^{(n)}=F(x^{(n-1)})\le F(x)\le x.
		\]
		The first inequality makes the iterates monotone; the second keeps every iterate inside the compact coordinate box $[0,x]$, where the limit can be taken.
		The iterates therefore converge coordinatewise to a limit
		$x^{(\infty)}\le x$, and continuity of each coordinate gives
		$F(x^{(\infty)})=x^{(\infty)}$. The same simultaneous
		induction bounds the iterates by any certificate, so $x^{(\infty)}$
		is the least fixed point and lies below every certificate. Conversely, a
		limit in $[0,1)^{\mathcal S_q}$ is a fixed point by continuity, hence a
		certificate.
		
		(b) A vector $y$ on the types lifts to $x_s=y_{\theta(s)}$, where
		$\theta(s)$ is the type of $s$, and $F(x)_s$ is the grouped update at
		$\theta(s)$; so certificates lift. Conversely, if $F$ has a certificate,
		the iterates in~(a) are constant on types by induction, because the row
		of a state depends only on its type. So is their limit, which defines a
		certificate on the types.
		
		(c) An element $\gamma\in\Gamma$ maps a move $(v,a,u)$ to
		$(\gamma v,\gamma a,\gamma u)$. Since $\gamma$ preserves the data, it maps
		exact histories to exact histories, with $B(\gamma h)=\gamma B(h)$ and
		$\gamma(s\star_q(a,u))=(\gamma s)\star_q(\gamma a,\gamma u)$. The row of
		$\gamma s$ is therefore the image of the row of $s$: options correspond,
		with equal coefficients and labels $\gamma\tau$, and so do their
		children. For $\Gamma$-invariant moduli the weights agree, so the orbits of
		$\Gamma$ on $\mathcal S_q$ are the types of a grouped presentation. There
		are finitely many orbits: moving the first site of a state to one of
		finitely many orbit representatives, and using that each site has
		finitely many moves, leaves finitely many histories of at most $q$ moves.
	\end{proof}
	
	\subsection{The canonical exact branch}
	
	\begin{proof}[Proof of Proposition~\ref{prop:canonical-exact-branch}]
		Fix $0<\nu<R$ and choose $\nu_*$ with
		$\nu<\nu_*<R$. For a finite $U$ and every
		$0<t\le\nu_*$, Theorem~\ref{thm:general-finite-criterion}
		gives $P_W(t)>0$ for every $W\subseteq U$, and bottom-up evaluation
		of~\eqref{deletion-exact-recursion} gives ratios in $[0,1)$. By induction
		from the leaves, $X_{U,v}(t)/t$ is nondecreasing in $t$: it is a sum of
		products of factors $(1-X_{W,u}(t))^{-1}$, and each child ratio
		$X_{W,u}(t)$ is $t$ times a nondecreasing function. Hence
		\begin{equation}\label{deletion-exact-gap}
			0\le X_{U,v}(\nu)
			\le\frac{\nu}{\nu_*}X_{U,v}(\nu_*)<\frac{\nu}{\nu_*}.
		\end{equation}
		
		Let $X^{\nu,0}=0$ and $X^{\nu,N+1}_h=\Phi_{\nu,h}(X^{\nu,N})$ for every
		ambient exact history $h$. Thus $X^{\nu,N}_h$ evaluates the ambient exact
		tree below $h$ to depth $N$ with zero boundary values. Only finitely many
		histories enter, so this evaluation takes place in a finite region: let
		$W$ consist of the sites of these histories and of $h$, together with
		the activation and deletion supports of the options used by $h$ and of
		all options at the endpoints of these histories. Every availability test
		and every factor set involved is then the same in $W$ as in $V$, so
		$X^{\nu,N}_h$ is the depth-$N$ truncation, with zero boundary values, of
		the exact tree of $W$ at $h$. Since the updates are increasing and exact
		ratios are nonnegative, induction from the boundary bounds this
		truncation by the exact ratio $X_{W_h,v(h)}(\nu)$, hence by $\nu/\nu_*$
		by~\eqref{deletion-exact-gap}.
		
		The approximants increase with $N$, because $X^{\nu,1}\ge0=X^{\nu,0}$ and
		the update is increasing. The limit
		\begin{equation}\label{eq:canonical-branch-limit}
			X_h^\nu=\lim_{N\to\infty}X_h^{\nu,N}
		\end{equation}
		therefore exists and lies in $[0,\nu/\nu_*]$, and since every row is
		finite it satisfies $X^\nu_h=\Phi_{\nu,h}(X^\nu)$. Because the preceding estimate holds for every $\nu_*\in(\nu,R)$, letting $\nu_*\uparrow R$ gives $X_h^\nu\le\nu/R$. An available option
		contributes at least $c_*\nu$, also when its product is empty, and a
		history without available options has value zero. If $Y$ is any
		$[0,1)$-valued exact branch with $\Phi_\nu(Y)\le Y$, induction gives
		$X^{\nu,N}\le Y$ for every $N$, which proves minimality. The construction
		commutes with every symmetry of the representation.
	\end{proof}
	
	\subsection{Comparison with the shorter exact suffix}
	
	\begin{proof}[Proof of Lemma~\ref{lem:suffix-comparison}]
		Every $\sigma_j(s)$ is exact, because it is a
		contiguous subhistory of at most $q$ moves of a memory-$q$ walk. Hence
		$Y_s^{(j)}=X^\nu_{\sigma_j(s)}$ is well defined. Fix $s$ with endpoint $v$ and let $h=\sigma_{j-1}(s)$. Its moves
		are among those of $s$, so $B(h)\subseteq B_q(s)$. Hence every option
		available at $s$ is available at $h$, and every factor $u$ of it at $s$
		is a factor at $h$. Since $j\le q$, the last $j$ moves of $s\star_q(a,u)$
		are those of $h$ followed by $(v,a,u)$, so
		\begin{equation}\label{deletion-suffix-alignment}
			\sigma_j\bigl(s\star_q(a,u)\bigr)=h\cdot(v,a,u)
		\end{equation}
		and $Y^{(j)}_{s\star_q(a,u)}=X^\nu_{h\cdot(v,a,u)}$. This includes short
		startup states. Thus the row of $F_{q,\nu}(Y^{(j)})$ at $s$ is the row of
		$\Phi_{\nu,h}(X^\nu)$ with some options and factors removed. Every factor
		is at least one, so
		$F_{q,\nu}(Y^{(j)})_s\le\Phi_{\nu,h}(X^\nu)=X^\nu_h=Y^{(j-1)}_s$ by
		Proposition~\ref{prop:canonical-exact-branch}.
	\end{proof}
	
	\subsection{Proof of completeness}
	
	\begin{proof}[Proof of Theorem~\ref{deletion-completeness}]
		If $\mathcal R$ has no option, the deletion identity gives $Z_U=Z_{U-v}$
		for every $v\in U$, so $Z_U=1$ for every finite $U$. Then $R=\infty$,
		every update vanishes identically, and the zero vector certifies every
		activity at every memory length, so $R_q=R$. If $(v,a)$ is an option, the
		deletion identity at $v$ on $U=A_{v,a}$ shows, since all coefficients are
		nonnegative, that the coefficient of $z_{\tau(v,a)}$ in $Z_U$ is at least
		$c_{v,a}$. Thus $\mathcal Z$ is nonconstant exactly when $\mathcal R$ has
		an option.
		
		Assume that $(v,a)$ is an option, and let $0<t<R$. The finite region
		$U=A_{v,a}$ satisfies condition~(i) of
		Theorem~\ref{thm:general-finite-criterion} at $t\one$, so
		$X_{U,v}(t)\in[0,1)$ by~\eqref{eq:general-exact-tree-ratio}. Since $a$ is
		available in $U$, \eqref{deletion-exact-recursion} gives
		$X_{U,v}(t)\ge c_{v,a}t\ge c_*t$. Hence $c_*t<1$ for every $t<R$, that is,
		$R\le1/c_*$. If $R=0$, soundness gives $R_q=0$, and~\eqref{deletion-rate}
		holds trivially.
		
		Fix $q\ge1$. For any $0<\lambda<R-1/(c_*q)$, choose
		\[
		\lambda+\frac1{c_*q}<\nu<R.
		\]
		Define $Y^{(j)}$ as in Lemma~\ref{lem:suffix-comparison}. The canonical
		branch gives $0\le Y^{(j)}\le\nu/R<1$, and suffix comparison gives
		$F_{q,\nu}(Y^{(j)})\le Y^{(j-1)}$ for $1\le j\le q$.
		Lemma~\ref{lem:geometric-suffix-averaging} therefore supplies the vector
		$\bar x$ in~\eqref{eq:geometric-suffix-average}, with
		\[
		0\le\bar x\le\nu/R<1,\qquad
		F_{q,\nu}(\bar x)_s\le\bar x_s+\frac1q.
		\]
		At a state with an available option, the memory update contains a term
		of coefficient at least $c_*\nu$, whose reciprocal factors are all at
		least one. Thus $F_{q,\nu}(\bar x)_s\ge c_*\nu$. By linearity in
		the activity,
		\begin{align*}
			F_{q,\lambda}(\bar x)_s
			&=F_{q,\nu}(\bar x)_s
			-\frac{\nu-\lambda}{\nu}F_{q,\nu}(\bar x)_s\\
			&\le\bar x_s+\frac1q-c_*(\nu-\lambda).
		\end{align*}
		At a zero row $F_{q,\lambda}(\bar x)_s=0\le\bar x_s$.
		Consequently $\bar x$ is a certificate whenever
		\begin{equation}\label{deletion-averaging-condition}
			\nu-\lambda\ge\frac1{c_*q},
		\end{equation}
		and the slack is positive at every nonzero row when this inequality is
		strict. Our choice of $\nu$ makes it strict.
		
		Taking the supremum over $\lambda<R-1/(c_*q)$ gives
		$R_q\ge R-1/(c_*q)$ whenever the right-hand side is positive.
		Otherwise $R_q\ge0$ gives the asserted lower bound. Soundness yields
		$R_q\le R$, and the lower bound tends to $R$ as $q\to\infty$.
		Together with nesting, this proves $R_q\uparrow R$.
		
		Finally, every $\lambda\in(0,R-1/(c_*q))$ has a certificate with
		coordinates uniformly below one and positive slack at every state with an
		available option, also on every finite grouped presentation. Indeed, fix
		$\lambda<\lambda'<R-1/(c_*q)$. Since
		$F_{q,\lambda'}$ has a certificate with coordinates at most some $b<1$,
		Proposition~\ref{prop:general-finite-presentation}(a) gives a least fixed
		point $y\le b$, and the proof of part~(b) shows that $y$ is constant on
		the types of every finite grouped presentation. By linearity,
		$F_{q,\lambda}(y)=(\lambda/\lambda')y$, and $y_s\ge c_*\lambda'$ at every
		state with an available option, so the slack there is at least
		$c_*(\lambda'-\lambda)$.
	\end{proof}
	
	\subsection{Error bounds}
	
	\begin{proof}[Proof of Corollary~\ref{cor:general-memory-error}]
		The bounds in~\eqref{deletion-rate} give $0\le R-R_q\le1/(c_*q)$.
		If $R>0$, dividing by $R$ gives
		$0\le1-R_q/R\le1/(c_*Rq)$. The latter is at most $\varepsilon$
		whenever $q\ge\lceil1/(c_*R\varepsilon)\rceil$.
	\end{proof}

	\subsection{The order of the rate on cycles}
	
	\begin{proof}[Proof of Proposition~\ref{prop:cycle-rate}]
		\emph{Exact radius.} The independence polynomial of the path $P_m$ on $m$
		vertices has zeros $-1/(4\cos^2(j\pi/(m+2)))$, $1\le j\le\lceil m/2\rceil$,
		and that of $C_n$ has zeros $-1/(4\cos^2((2j-1)\pi/(2n)))$,
		$1\le j\le\lfloor n/2\rfloor$. For completeness, let
		$r_\pm=(1\pm\sqrt{1+4z})/2$, so $r_++r_-=1$ and
		$r_+r_-=-z$. The path recurrence and its initial conditions give
		$Z_{P_m}=(r_+^{m+2}-r_-^{m+2})/(r_+-r_-)$; hence a path zero has
		$(r_+/r_-)^{m+2}=1$, which gives
		$z=-1/(4\cos^2(j\pi/(m+2)))$. Likewise, the deletion identity
		$Z_{C_n}=Z_{P_{n-1}}+zZ_{P_{n-3}}$ gives $Z_{C_n}=r_+^n+r_-^n$, so a cycle zero has
		$(r_+/r_-)^n=-1$ and therefore
		$z=-1/(4\cos^2((2j-1)\pi/(2n)))$. A proper induced subgraph of $C_n$ is a
		disjoint union of paths with at most $n-1$ vertices, whose zeros have
		modulus at least $1/(4\cos^2(\pi/(n+1)))$. Since $\pi/(2n)<\pi/(n+1)$, the
		minimum over all regions is attained by $C_n$, and
		$R=1/(4\cos^2(\pi/(2n)))$. The cycle is its own line graph, and the
		matchings of a path on $m$ vertices are the independent sets of a path on
		$m-1$ vertices, so the matching family has the same radius.
		
		\emph{Memory levels.} Let $\pi:\mathbb Z\to C_n$ be the covering map, and
		lift the local orders periodically. A memory-$q$ state on $C_n$ is an
		exact history of at most $q$ moves; its sites, together with its retained
		departures, occupy at most $q+2$ consecutive vertices for independent
		sets, the extra one being a spurned neighbor behind the start, and at
		most $q+1$ for matchings. When $q\le n-3$, respectively $q\le n-2$, this
		arc is proper, so the history lifts to an exact history on~$\mathbb Z$,
		and a neighbor of the endpoint is a retained departure on $C_n$ exactly
		when its lift is one on~$\mathbb Z$. Hence $\pi$ identifies the memory-$q$
		system of $\mathbb Z$, modulo translation by~$n$, with that of~$C_n$,
		including every option and child occurrence.
		
		On $\mathbb Z$ a departure deletes the vertex left, so for $q\ge1$ no
		memory walk reverses and every memory history is exact. The exact value
		of a history depends only on its endpoint and the direction of its last
		move. The canonical exact branch of
		Proposition~\ref{prop:canonical-exact-branch} therefore defines a
		memory-$q$ certificate at every $\nu<R(\mathbb Z)$, and
		$R_q(\mathbb Z)=R(\mathbb Z)=\lim_m1/(4\cos^2(\pi/(m+2)))=1/4$ for both
		models. A certificate on $C_n$ lifts to $\mathbb Z$, so $R_q(C_n)\le1/4$.
		Conversely, for $t<1/4$ the least fixed point on~$\mathbb Z$
		(Proposition~\ref{prop:general-finite-presentation}) is invariant under
		translation by~$n$, so it descends to a certificate on~$C_n$. Thus
		$R_q(C_n)=1/4$. Finally, $\tan x\ge x$ gives the bound
		in~\eqref{eq:cycle-rate}.
	\end{proof}

    \subsection{Finite and Effective Grouped Presentations on Periodic Graphs}

    Recall from Proposition~\ref{prop:general-finite-presentation}(c)
    that if a group $\Gamma$ acts on $V$, the options, and the labels,
    preserving supports, coefficients, orders, and labels, with finitely
    many orbits on $V$, then every $\mathcal S_q$ has a finite grouped
    presentation for all $\Gamma$-invariant moduli, those with
    $p_{\gamma\tau}=p_\tau$, in particular at uniform moduli.
    We now characterize when the local orders can be chosen so that such a group $\Gamma$ exists.
    
    \begin{proposition}[Invariant local orders]
    \label{prop:invariant-local-orders}
    Fix the supports, coefficients, and labels of a positive local
    deletion representation, and suppose that $\Gamma$ acts on its
    sites, options, and labels, preserving these data, with finitely
    many orbits on $V$. There exists a $\Gamma$-invariant choice of
    the local total orders if and only if, for every site-option pair
    $(v,a)$, its stabilizer
    \[
        \Gamma_{v,a}
        :=\{\gamma\in\Gamma:\gamma v=v,\ \gamma a=a\}
    \]
    fixes $D_{v,a}\setminus\{v\}$ pointwise.
    
    Whenever this condition holds, the resulting ordered representation
    has a finite grouped presentation of every $\mathcal S_q$ at all
    $\Gamma$-invariant moduli. In particular, the condition holds if
    $\Gamma$ acts freely on $V$.
    \end{proposition}
    
    \begin{proof}
    Suppose first that the local orders are $\Gamma$-invariant.
    For any site-option pair $(v,a)$ and any $\gamma\in\Gamma_{v,a}$,
    preservation of deletion supports makes $\gamma$ a permutation of
    $D_{v,a}\setminus\{v\}$. Invariance of the local order makes this
    permutation order-preserving. Every order-preserving permutation
    of a finite totally ordered set is the identity. Hence
    $\Gamma_{v,a}$ fixes $D_{v,a}\setminus\{v\}$ pointwise.
    
    Conversely, suppose that this stabilizer condition holds.
    Choose one representative $(v_i,a_i)$ from each $\Gamma$-orbit
    of site-option pairs, and choose an arbitrary total order
    $\prec_i$ on $D_{v_i,a_i}\setminus\{v_i\}$.
    For $(v,a)=\gamma(v_i,a_i)$, define
    \[
        u\prec_{v,a}w
        \quad\Longleftrightarrow\quad
        \gamma^{-1}u\prec_i\gamma^{-1}w,
        \qquad
        u,w\in D_{v,a}\setminus\{v\}.
    \]
    This definition is independent of the transporter $\gamma$.
    Indeed, if also $(v,a)=\gamma'(v_i,a_i)$, then
    $\gamma'^{-1}\gamma\in\Gamma_{v_i,a_i}$, so
    $\gamma'^{-1}\gamma$ fixes
    $D_{v_i,a_i}\setminus\{v_i\}$ pointwise.
    Thus $\gamma$ and $\gamma'$ induce the same bijection from the
    representative's ordered domain to $D_{v,a}\setminus\{v\}$,
    and consequently the same transported order.
    
    These orders are $\Gamma$-invariant: if $\eta\in\Gamma$, then
    $\eta\gamma$ transports the representative to
    $(\eta v,\eta a)$, and the definition gives
    \[
        u\prec_{v,a}w
        \quad\Longleftrightarrow\quad
        \eta u\prec_{\eta v,\eta a}\eta w.
    \]
    The orders do not enter the deletion identity, so choosing them
    in this way preserves the positive local deletion representation.
    All hypotheses of
    Proposition~\ref{prop:general-finite-presentation}(c) now hold,
    which gives the asserted finite grouped presentations.
    
    Finally, if $\Gamma$ acts freely on $V$, then
    $\Gamma_{v,a}\subseteq\Gamma_v=\{1\}$ for every site-option pair.
    The stabilizer condition is therefore automatic.
    \end{proof}
    
    For the independent-set representation of a connected, locally
    finite, simple graph $G=(V,E)$, each vertex has a unique option and
    $D_v\setminus\{v\}=N(v)$, where
    $N(v)=\{u\in V:\{u,v\}\in E\}$.
    These unordered deletion data are equivariant under graph
    automorphisms:
    \[
        \gamma N(v)=N(\gamma v)
        \qquad
        (\gamma\in\operatorname{Aut}(G),\ v\in V).
    \]
    For $\Gamma\leq\operatorname{Aut}(G)$, the condition in
    Proposition~\ref{prop:invariant-local-orders} therefore becomes
    \[
        \Gamma_v\text{ fixes }N(v)\text{ pointwise}
        \qquad\text{for every }v\in V.
    \]
    By connectedness, this is equivalent to $\Gamma$ acting freely
    on $V$. Indeed, under the displayed condition, an element fixing
    one vertex fixes its neighbors, then their neighbors, and hence
    every vertex; it is therefore the identity. The converse follows
    immediately from triviality of the vertex stabilizers.
    Consequently, the independent-set representation admits local
    orders preserved by a group with finitely many vertex orbits
    if and only if $\operatorname{Aut}(G)$ contains a subgroup
    acting freely on vertices with finitely many vertex orbits.
    
    For $d\geq1$, a connected $d$-periodic graph is a pair
    $(G,\Gamma)$, where $G$ is an infinite, connected, locally
    finite, simple graph and
    $\Gamma\leq\operatorname{Aut}(G)$ is isomorphic to
    $\mathbb Z^d$, acts freely on $V$, and satisfies
    $|V/\Gamma|<\infty$; see
    \cite[Definition~2.1]{BorceaStreinu2010}.
    The subgroup $\Gamma$ is called the periodicity group or
    period lattice. Every connected periodic graph therefore satisfies the
    criterion above, with its periodicity group $\Gamma$ and, thus,
    Proposition~\ref{prop:invariant-local-orders} supplies
    $\Gamma$-invariant local orders.

    To make the resulting presentations effective, fix generators
    identifying $\Gamma$ with $\mathbb Z^d$, and write $\gamma_z$ for the
    element corresponding to $z\in\mathbb Z^d$. Choose vertex-orbit
    representatives $r_1,\ldots,r_k$. Every vertex has a unique expression
    $\gamma_z r_i$, which we encode as $(i,z)$. The finite lists
    \[
        L_i=\{(j,\delta):\gamma_\delta r_j\in N(r_i)\},
        \qquad 1\le i\le k,
    \]
    determine all neighbors by translation:
    $N((i,z))=\{(j,z+\delta):(j,\delta)\in L_i\}$.
    A total order on each $L_i$ specifies a fixed $\Gamma$-invariant
    neighbor order. These ordered lists constitute the finite periodic
    description used as input below.

    \begin{proposition}[Effective presentations on periodic graphs]
    \label{prop:periodic-effective-presentation}
    For independent sets on a connected periodic graph $(G,\Gamma)$,
    the finite periodic description above and an integer $q\ge0$
    suffice to construct a finite grouped presentation of
    $\mathcal S_q$. The algorithm builds one truncated exact-history
    tree rooted at each $r_i$, and adds transitions from its depth-$q$
    states to normalized depth-$q$ states in these trees. It outputs
    all types, startup types, and transition multiplicities, with
    \[
        N_q\le k\sum_{\ell=0}^q\Delta^\ell,
        \qquad \Delta=\max_i|L_i|.
    \]
    The presentation works at uniform moduli and, symbolically, at all
    $\Gamma$-invariant moduli $p_{\gamma_z r_i}=p_i$. In particular,
    independent sets on every connected periodic graph admit effective
    finite grouped presentations.
    \end{proposition}

    \begin{proof}
    First construct the tree $\mathcal T_i^{(q)}$ of all ambient exact
    histories $s=(v_0,\ldots,v_\ell)$ with $v_0=r_i$ and $\ell\le q$.
    Begin with $(r_i)$ and $B((r_i))=\varnothing$. At a node of depth
    $\ell<q$, enumerate every $u\in N(v_\ell)\setminus B(s)$, create
    the child $su=(v_0,\ldots,v_\ell,u)$, and compute
    \[
        B(su)=B(s)\cup
        \bigl(\{v_\ell\}\cup
        \{w\in N(v_\ell):w\prec_{v_\ell}u\}\bigr).
    \]
    Every operation is effective on the integer coordinates and the
    ordered lists $L_i$. Each node has at most $\Delta$ children, which
    proves the displayed bound on the total number of nodes. Nodes of
    depth less than $q$ are the startup types; the roots are included
    also when $q=0$.

    Next add the transitions from depth $q$. For a node
    $s=(v_0,\ldots,v_q)$ and each
    $u\in N(v_q)\setminus B(s)$, form
    \[
        t=\begin{cases}
            (v_1,\ldots,v_q,u),&q\ge1,\\
            (u),&q=0.
        \end{cases}
    \]
    This is exactly the memory successor: legality is checked before
    the oldest departure is discarded. Write the first vertex of $t$
    uniquely as $\gamma_z r_j$, and set
    \[
        \operatorname{can}(t)=\gamma_{-z}t.
    \]
    In coordinates this subtracts $z$ from every translation coordinate
    in $t$. The appended history $su$ is exact, and dropping its first
    move only removes forbidden sites. Thus $t$ is exact, and translation
    preserves exactness.
    Consequently $\operatorname{can}(t)$ is an already stored
    depth-$q$ node of $\mathcal T_j^{(q)}$. Add a directed transition
    from $s$ to that node. All admissible neighbor occurrences are
    retained, even when several transitions have the same target.
    Nodes that terminate before depth $q$ keep their empty transition
    rows.

    Every ambient state has exactly one normalized representative in
    these trees: translate its first vertex to the representative of
    its vertex orbit. Thus the stored nodes are in bijection with
    $\mathcal S_q/\Gamma$. The fixed neighbor orders give
    $B(\gamma s)=\gamma B(s)$, and translation commutes with extension
    and truncation. Hence the listed transitions are precisely the
    successor-orbit occurrences of every state in the corresponding
    class. If $m_{\alpha\beta}$ counts transitions from a stored state
    $\alpha$ to a stored state $\beta$, and the endpoint of $\alpha$
    belongs to the orbit of $r_j$, its grouped update is
    \[
        (F_{q,\mathbf p}^{\mathrm{grp}}x)_\alpha
        =p_j\prod_\beta(1-x_\beta)^{-m_{\alpha\beta}}.
    \]
    This is the exact grouped row, including multiplicities; set every
    $p_j$ equal to the uniform modulus for the uniform presentation.
    Finite enumeration and integer arithmetic therefore output all
    the data required for effectivity.
    \end{proof}

    The added transitions join leaves of the same truncated tree when
    there is one vertex orbit. With several vertex orbits they may join
    different trees: the target tree is determined by the first vertex
    of the retained suffix. Thus the construction is a finite directed
    state graph obtained from the representative trees, and need not
    remain a tree after the leaf transitions are added.

	% ===== APPENDIX: app_applications.tex =====

	% ===== APPENDIX: app_algorithms.tex =====
	\section{Algorithmic proofs}
	\label{app:algorithmic-proofs}
	\label{app:effectivity}
	
	This appendix supplies the search, coefficient, arithmetic, and
	interpolation arguments for Section~\ref{sec:effectivity}, including the
	algorithm that computes the uniform radius.
	
	\subsection{Exact verification and rational witnesses}
	
	Fix a positive local deletion representation~$\mathcal R$ with rational
	option coefficients and effective presentations
	(Section~\ref{sec:memory-hierarchy}). Each output row lists every
	available option with its coefficient and its child-type occurrences;
	empty lists and repeated occurrences are retained. The mere existence of
	a finite presentation, for instance by an orbit count, does not supply
	such an algorithm.
	
	For rational $t>0$ and rational $0<x_s<1$, the strict inequalities
	\begin{equation}\label{eq:general-rational-certificate}
		t\sum_{a\text{ available at }s}c_{v,a}
		\prod_{u\text{ a factor of }a}(1-x_{s\star_q(a,u)})^{-1}
		<x_s
		\qquad\text{for every state }s
	\end{equation}
	are checked exactly by rational arithmetic. Clearing the positive
	denominators reduces each check to an integer comparison. The verifier
	needs the complete finite presentation, including startup states; it never
	constructs the unfolded tree. Directed loops, repeated child types, and
	empty products do not change this procedure.
	
	Monotone iteration can help find a candidate. Proposition~\ref{prop:general-finite-presentation}(a)
	shows that a supersolution below one bounds every zero iterate and that
	their limit is the least fixed point. On a finite presentation, convergence
	to a fixed point below one is therefore equivalent to existence of a loss
	certificate. A row with no options remains zero. Numerical convergence is
	not itself a proof: the final rational vector, or rigorous enclosing
	intervals, must satisfy all the certificate inequalities.

	The next subsection bounds the
	search directly and gives an explicit running time for computing~$R$.
	
	{
\subsection{Computing the exact radius}
	\label{app:compute-radius}
	
	Fix a finite grouped presentation at memory $q$, with state set $S$,
	$N=|S|$, and uniform update $F_{q,t}=tG$, where $G_s(x)$ sums
	$c_{s,a}\prod_u(1-x_u)^{-1}$ over the options of row~$s$ and the factor
	occurrences of each option. Every coefficient is at least $c_*$. A row
	with no options has $G_s\equiv0$; every other row has $G_s(x)\ge c_*$ on
	$[0,1)^S$. For $b\in\mathbb N$, let $\lceil y\rceil_b$ round each
	coordinate of $y$ up to the grid $2^{-b}\mathbb Z$.
	
	\begin{lemma}[Quantitative certificate search]\label{lem:quantitative-search}
		Let $t>0$ and $0<\eta\le1$, put $t'=(1+\eta)t$ and $t''=(1+\eta)^2t$, and
		choose $b$ with $2^{-b}\le\eta t''c_*/(1+\eta)$. Define $y^0=0$ and
		$y^{k+1}=\lceil t'G(y^k)\rceil_b$. If $F_{q,t''}$ has a certificate, then
		for some $1\le k\le\lfloor N/(\eta t'c_*)\rfloor+1$ the vector $y^k$ is a
		certificate for $F_{q,t}$, that is, $y^k\in[0,1)^S$ and
		$tG(y^k)\le y^k$.
	\end{lemma}
	
	\begin{proof}
		Let $z\in[0,1)^S$ satisfy $t''G(z)\le z$. Rows with $G_s\equiv0$ keep
		$y^k_s=0$ and satisfy everything below; consider the other rows. Since $G$
		and rounding up are monotone, induction gives
		$y^0\le y^1\le\cdots$. If $y^k\le z$, then
		$t'G(y^k)\le(t'/t'')z=z/(1+\eta)$, and rounding adds less than
		$2^{-b}\le\eta z_s/(1+\eta)$, because $z_s\ge t''G_s(z)\ge t''c_*$; hence
		$y^{k+1}\le z$. By induction $y^k\le z<1$ for all $k$.
		
		For $k\ge1$, $y^k_s\ge t'G_s(0)\ge t'c_*$. Call a step $k\ge1$ bad if
		$y^{k+1}_s>(1+\eta)y^k_s$ for some row~$s$; then $y^{k+1}_s-y^k_s>\eta
		t'c_*$. Each coordinate increases by less than one in total, so there are
		fewer than $N/(\eta t'c_*)$ bad steps. Among the first
		$\lfloor N/(\eta t'c_*)\rfloor+1$ steps, at least one is good, because
		there are fewer bad steps than this number. For such a step~$k$,
		$tG(y^k)=t'G(y^k)/(1+\eta)\le y^{k+1}/(1+\eta)\le y^k$.
	\end{proof}
	
	\begin{corollary}[Constructive strict rational certificates]
		\label{prop:general-rational-witness}
		For every rational $0<t<R(\mathcal Z)$ and every sufficiently
		large memory level $q$, the memory-$q$ presentation admits a positive
		rational vector satisfying~\eqref{eq:general-rational-certificate}.
		Under effective presentations, such a vector is found by dovetailing the
		finite searches of Lemma~\ref{lem:quantitative-search}.
	\end{corollary}
	\begin{proof}
		For all sufficiently large $q$, one has $R_q>t$. Enumerate
		rational pairs $(t_1,\eta)$ with $t<t_1$ and $0<\eta\le1$, and run the
		finite search of Lemma~\ref{lem:quantitative-search} for each pair. Some
		pair satisfies $(1+\eta)^2t_1<R_q$, so its search returns a rational
		certificate $y$ at activity~$t_1$. Every nonzero row then satisfies the
		inequality strictly at activity~$t$, because the update is linear in the
		activity and $t<t_1$; moreover its coordinate is positive. Coordinates
		of zero rows may still equal zero. Increase all such coordinates by a
		common sufficiently small positive rational amount. There are finitely
		many rows, the nonzero-row inequalities already have positive slack, and
		the update is continuous on the finite box below one, so a small enough
		perturbation preserves every strict inequality. The zero-row inequalities
		then become $0<x_s$. This gives~\eqref{eq:general-rational-certificate}.
	\end{proof}
	
	Put
	\[
	 K=\left\lfloor\frac{N}{\eta t'c_*}\right\rfloor+1.
	\]
	A run computes $y^1,\ldots,y^K$ in order. After computing $y^k$, it
	returns success if $y^k\in[0,1)^S$ and $tG(y^k)\le y^k$. It returns
	failure immediately if some coordinate of $y^k$ is at least~$1$, before
	evaluating another reciprocal; if neither event has occurred by $k=K$, it
	also returns failure.
	Every iterate examined before failure has coordinates on a $2^{-b}$ grid
	in $[0,1)$, so its numerators and denominators have $O(b)$ bits. Because each row has at most $M$ listed entries, counting
	both option headers and factor occurrences, an exact certificate test and
	one outward-rounded update have bit cost polynomial in $N,M,b$ and the
	maximum binary encoding length $H$ of the coefficients and of $t$. A successful run
	outputs a certificate for~$t$, proving $t\le R_q\le R$. If the run
	fails, Lemma~\ref{lem:quantitative-search} implies that
	$F_{q,t''}$ has no certificate; hence
	\[
	 R_q\le t''=(1+\eta)^2t.
	\]
	
	\begin{proof}[Proof of Theorem~\ref{thm:compute-radius}]
		Since $\mathcal Z$ is nonconstant, $R\le1/c_*$ by
		Theorem~\ref{deletion-completeness}. First take $q=\lceil2/(c_*\varepsilon)\rceil$ and let $\eta=c_*\varepsilon/10$ and
		$t_j=(1+\eta)^{-2j}/c_*$. Run Lemma~\ref{lem:quantitative-search} at
		$t=t_0,t_1,\ldots$ until the first success $j^*$, or until
		$t_j<\varepsilon/4$.
		
		If $j^*$ exists, put $\ell=t_{j^*}\le R$. If $j^*=0$, then $R=1/c_*$ and we
		output $u=\ell$. Otherwise the failure at $t_{j^*-1}$ gives
		$R_q\le(1+\eta)^4\ell$, and Corollary~\ref{cor:general-memory-error} gives
		\[
		R\le R_q+\frac1{c_*q}\le(1+\eta)^4\ell+\frac\varepsilon2=:u.
		\]
		Since $\ell\le1/c_*$ and $(1+\eta)^4-1\le5\eta$ for $\eta\le1/10$,
		$u-\ell\le5\eta/c_*+\varepsilon/2=\varepsilon$.
		If no run succeeds, let $j$ be the first index with
		$t_j<\varepsilon/4$. Then $j\ge1$, the run at $t_{j-1}$ failed, and
		$t_{j-1}=(1+\eta)^2t_j$. The failure rule therefore gives
		\[
		 R_q\le(1+\eta)^2t_{j-1}
		      =(1+\eta)^4t_j
		      <\frac{(1+\eta)^4}{4}\,\varepsilon
		      <\frac{\varepsilon}{2},
		\]
		because $\eta\le1/10$. Since
		$1/(c_*q)\le\varepsilon/2$, Corollary~\ref{cor:general-memory-error}
		now yields $R\le R_q+1/(c_*q)<\varepsilon$. We output $\ell=0$ and
		$u=\varepsilon$.
		
		The stopping index satisfies
		\[
		 j\le \frac{\log(4/(c_*\varepsilon))}{2\log(1+\eta)}+1,
		\]
		so this also bounds the number of runs. Write
$B=\operatorname{bit}(c_*)+\operatorname{bit}(\varepsilon)$ for the
input encoding length. Since $\eta=c_*\varepsilon/10$, exact exponentiation
gives
\[
\operatorname{bit}(t_j)=O((j+1)B),\qquad
j=O\!\left(\frac{\log(4/(c_*\varepsilon))}{c_*\varepsilon}\right).
\]
Each run has $O(N_q/(c_*^2\varepsilon^2))$ iterations, since
$t\ge\varepsilon/4$. An iteration uses polynomially many bit operations
in $N_q,M,H_q$, the grid precision
$b=O(\log(2/(c_*\varepsilon)))$, and $(j+1)B$.
Thus the total arithmetic cost is polynomial in
$N_q,M,H_q,1/\varepsilon,1/c_*$ and the input bit lengths. With $k$ site orbits, there are at most $k\sum_{j\le q}M^j\le kM^{q+1}$
		histories of at most $q$ moves from the orbit representatives, which gives
		the bound on $N_q$. With bounded local data $H_q=O(1)$, and enumerating
		these histories takes time polynomial in $N_q$, so the total time is
		$\operatorname{poly}(k,1/\varepsilon,1/c_*)\,
		M^{O(1/(c_*\varepsilon))}$.
		Theorem~\ref{thm:quadratic} gives $R-R_q\le\varepsilon/2$ for
		$q=\lceil\pi\sqrt{2/(c_*\varepsilon)}\rceil$. The same search applies using $d_q/c_*\le\varepsilon/2$ in place of
$1/(c_*q)\le\varepsilon/2$. In the successful case with $j^*>0$,
\[
R\le R_q+d_q/c_*\le(1+\eta)^4\ell+\varepsilon/2=:u.
\]
The output $u$ therefore remains rational; no trigonometric value enters
the output arithmetic. The cases $j^*=0$ and no success are unchanged.
Under bounded local data the history-enumeration factor is
$M^{O(1/\sqrt{c_*\varepsilon})}$.
	\end{proof}
	
	The lower endpoint comes with a certificate, while the upper endpoint
	rests on the completeness rate rather than on a witness. Exact computations
	on finite regions give independent upper bounds: by
	Proposition~\ref{prop:general-finite-radius}, $R_U$ is the first positive
	zero of $P_U(t)$, which exact real-root isolation encloses, and
	$R\le R_U$ for every finite~$U$.

}

\subsection{Coefficient locality and induced-subgraph weights}
{
\label{sec:deletion-coefficients}
\begin{lemma}[Coefficient locality]\label{lem:deletion-coefficient-locality}
		For a positive local deletion representation and $k\ge0$, put
		\begin{equation}\label{eq:deletion-mobius-coefficients}
			e_k(U)=[z^k]Z_U(z\one),\qquad
			\widehat e_k(S)=\sum_{T\subseteq S}(-1)^{|S|-|T|}e_k(T).
		\end{equation}
		Then $\widehat e_k(S)\ge0$. If every activation support has size at most
		$r$, then $\widehat e_k(S)=0$ unless $k\le |S|\le rk$, and
		\begin{equation}\label{eq:deletion-coefficient-support}
			e_k(U)=\sum_{\substack{S\subseteq U\\|S|\le rk}}\widehat e_k(S).
		\end{equation}
	\end{lemma}
	Apply the deletion identity at $v\in S$ inside the alternating sum; the
	residual $T\setminus D_{v,a}$ does not see the sites of
	$(D_{v,a}\setminus A_{v,a})\cap S$, so including or omitting them
	cancels. This leaves
	$\widehat e_k(S)=\sum_a c_{v,a}\widehat e_{k-1}(S\setminus A_{v,a})$ over
	the options with $A_{v,a}\subseteq S$ and $D_{v,a}\cap S=A_{v,a}$, so $S$
	is a disjoint union of $k$ activation supports
	(Appendix~\ref{app:algorithmic-proofs}). No bound on deletion supports is
	needed: independent sets have activation size one at any degree.
	
	A \emph{graph polynomial} assigns to each finite graph $H$ a polynomial
	$p(H,z)$, invariant under isomorphism, with $p(\varnothing,z)=p(H,0)=1$;
	it is \emph{multiplicative} if
	$p(H_1\sqcup H_2,z)=p(H_1,z)\,p(H_2,z)$. It has \emph{deletion data} on
	$H$ if the family $(p(H[U],\cdot))_{U\subseteq V(H)}$ has a positive local
	deletion representation with sites $V(H)$, and \emph{efficient} deletion
	data if on every $n$-vertex graph it has rational deletion data of
	activation size at most a fixed $r$, constructible in time $\exp(O(n))$.
	Patel and Regts call $p$ a
	\emph{bounded induced graph counting polynomial} (BIGCP) if the
	coefficient of $z^k$ is a combination of the numbers of induced subgraphs
	of $H$ isomorphic to graphs with $O(k)$ vertices, with weights computable
	in exponential time (Definition~\ref{def:algorithmic-bigcp}). By
	Lemma~\ref{lem:deletion-coefficient-locality}, a multiplicative graph
	polynomial with efficient deletion data is a BIGCP with bound $rk$ and
	nonnegative weights (Corollary~\ref{cor:deletion-bigcp}); examples are
	independent sets, matchings, and $r$-clique packings.
	
	\paragraph{Scope.}
	\label{sec:scope-limit}
	Without bounded activation the two classes are incomparable. The
	triangle-free induced-subset polynomial is a BIGCP whose value
	$1+3z+3z^2$ on $K_3$ has no real zero, which
	Proposition~\ref{prop:general-finite-radius} rules out for our class; the
	polynomial of vertex-disjoint cycle packings is in our class but is not a
	BIGCP (Appendix~\ref{app:scope-examples}).

}

	\begin{proof}[Proof of Lemma~\ref{lem:deletion-coefficient-locality}]
		Since $Z_T(\mathbf0)=1$ for every $T$ and $Z_\varnothing=1$, we have
		$e_0(T)=1$ and $e_k(\varnothing)=0$ for $k\ge1$; hence
		$\widehat e_0(S)=\sum_{T\subseteq S}(-1)^{|S|-|T|}=[S=\varnothing]$ and
		$\widehat e_k(\varnothing)=0$ for $k\ge1$.
		
		Let $k\ge1$ and $v\in S$. Group each
		$T'\subseteq S-v$ with $T'+v$. Their contributions have opposite signs,
		and the $e_k(T')$ term in the deletion identity for $e_k(T'+v)$ cancels
		the contribution from $T'$. Taking the coefficient of $z^k$ leaves
		\[
		\widehat e_k(S)=\sum_{T'\subseteq S-v}(-1)^{|S|-1-|T'|}
		\sum_{\substack{a\in\cA(v)\\A_{v,a}\subseteq T'+v}}
		c_{v,a}\,e_{k-1}(T'\setminus D_{v,a}).
		\]
		Fix an option $a$ with $A=A_{v,a}\subseteq S$ and $D=D_{v,a}$; options
		with $A\not\subseteq S$ never occur. The sets $T'$ that occur are
		exactly $T'=(A-v)\cup X\cup Y$ with $X\subseteq(D\setminus A)\cap S$ and
		$Y\subseteq S\setminus D$, and then $T'\setminus D=Y$ and
		$|S|-1-|T'|=|S\setminus A|-|X|-|Y|$. The term does not depend on $X$, and
		$\sum_{X}(-1)^{|X|}$ vanishes unless $(D\setminus A)\cap S=\varnothing$,
		that is, unless $D\cap S=A$. In that case $S\setminus D=S\setminus A$,
		and the sum over $Y$ is $\widehat e_{k-1}(S\setminus A)$. Therefore
		\begin{equation}\label{eq:deletion-mobius-recursion}
			\widehat e_k(S)=
			\sum_{\substack{a\in\cA(v)\\A_{v,a}\subseteq S,\;
					D_{v,a}\cap S=A_{v,a}}}
			c_{v,a}\widehat e_{k-1}(S\setminus A_{v,a}).
		\end{equation}
		
		By induction on $k$, \eqref{eq:deletion-mobius-recursion} and the initial
		values give $\widehat e_k(S)\ge0$. They also show that
		$\widehat e_k(S)\ne0$ only if $S$ is a disjoint union of $k$ activation
		supports: for $k=0$ this says $S=\varnothing$, and for $k\ge1$ a nonzero
		term requires $A_{v,a}\subseteq S$ and $\widehat e_{k-1}(S\setminus
		A_{v,a})\ne0$. Each activation support contains its root and has size at
		most~$r$, so $k\le|S|\le rk$. Finally, M\"obius inversion gives
		$e_k(U)=\sum_{S\subseteq U}\widehat e_k(S)$, which
		is~\eqref{eq:deletion-coefficient-support}.
	\end{proof}
	
	\begin{definition}[Effective BIGCP]\label{def:algorithmic-bigcp}
		A multiplicative graph polynomial $p$ is a bounded induced graph counting
		polynomial~\cite{patel-regts} if, for fixed constants $\alpha,\beta$ and
		every finite graph $H$,
		\begin{equation}\label{eq:algorithmic-bigcp-coefficients}
			[z^k]p(H,z)=
			\sum_{|V(J)|\le\alpha k}a_{J,k}\operatorname{ind}(J,H),
		\end{equation}
		where $J$ ranges over isomorphism classes of graphs,
		$\operatorname{ind}(J,H)$ is the number of sets $S\subseteq V(H)$ with
		$H[S]\cong J$, and the weights are computable in time exponential in
		$|V(J)|$. It is \emph{effective} if the weights are rational and computed
		exactly in $\beta^{|V(J)|}\operatorname{poly}(k)$ bit operations.
	\end{definition}
	We count bit operations rather than arithmetic operations because the
	weights and the coefficients computed from them are rationals whose bit
	lengths must stay polynomial for the Patel--Regts coefficient
	algorithm and its approximation consequence to run in polynomial time.
	
	\begin{corollary}[Effective graph polynomials from deletion]
		\label{cor:deletion-bigcp}
		Let $p$ be a fixed multiplicative graph polynomial. Suppose that, on every
		$n$-vertex graph $H$, an algorithm constructs in $\exp(O(n))$ bit
		operations rational deletion data for $p$ on $H$. If activation sizes are
		at most a fixed positive integer $r$, then $p$ is an effective BIGCP with
		$\alpha=r$ and nonnegative weights.
	\end{corollary}
	The weights in question are the M\"obius transforms
	\begin{equation}\label{eq:deletion-intrinsic-graph-weight}
		a_{J,k}=\sum_{T\subseteq V(J)}
		(-1)^{|V(J)|-|T|}[z^k]p(J[T],z).
	\end{equation}
	
	\begin{proof}[Proof of Corollary~\ref{cor:deletion-bigcp}]
		For each finite graph $J$, define $a_{J,k}$ by
		\eqref{eq:deletion-intrinsic-graph-weight}. For a graph $H$ and
		$S\subseteq V(H)$, the deletion data on $H$ represent
		$Z_T=p(H[T],\cdot)$ for every $T\subseteq S$, so isomorphism invariance
		gives $\widehat e_k(S)=a_{H[S],k}$. Lemma~\ref{lem:deletion-coefficient-locality}
		shows that these weights are nonnegative and vanish when $|V(J)|>rk$.
		Grouping the terms of~\eqref{eq:deletion-coefficient-support} by the
		isomorphism type of $H[S]$ gives~\eqref{eq:algorithmic-bigcp-coefficients}.
		
		To compute the weight on an $n$-vertex graph $J$, construct its rational
		deletion data and compute all $e_j(T)$ for $T\subseteq V(J)$ and
		$0\le j\le n$, in increasing order of $|T|$. For a nonempty $T$, choose
		one root $v\in T$ and use
		\[
		e_j(T)=e_j(T\setminus\{v\})+
		\sum_{\substack{a\in\cA(v)\\A_{v,a}\subseteq T}}
		c_{v,a}e_{j-1}(T\setminus D_{v,a}),
		\]
		with $e_0(T)=1$ and coefficients of negative order taken to be zero.
		Then take the alternating sum in~\eqref{eq:deletion-intrinsic-graph-weight}.
		There are $2^n$ subsets and at most $n+1$ coefficients for each.
		Moreover, the explicitly listed deletion data have total output
		length $\exp(O(n))$ by hypothesis, and hence contain at most
		$\exp(O(n))$ options. The dynamic program therefore uses
		$\exp(O(n))$ arithmetic operations.
		
		For bit cost, let $B$ be the total binary length of the rational
		coefficients and $M$ the number of options. Expanding the recurrence with
		the chosen root at each subset expresses every coefficient as a sum of at
		most $(M+1)^n$ products of at most $n$ input coefficients. If $Q$ is
		the product of the input denominators, then $Q^n$ is a common denominator.
		The common denominator $Q^n$ has $O(nB)$ bits. Each
		coefficient is a sum of at most $(M+1)^n$ products, so adding the terms
		costs at most $n\log(M+1)$ further bits; the final alternating sum over
		$2^n$ subsets adds at most $n$ bits. Thus numerator and denominator
		lengths are $O(nB+n\log(M+1)+n)$. The construction
		hypothesis bounds both $B$ and $M$ exponentially, so exact rational
		arithmetic still takes $\exp(O(n))$ bit operations. The empty graph is
		immediate, and $a_{J,k}=0$ for $k>n$. This proves the required effective
		bound.
	\end{proof}
	
	The corollary needs deletion data for the induced subgraphs of every
	finite graph, with its vertices as sites. The data chosen for different
	graphs need not be related, since the weights are intrinsic to $p$. A
	representation of a single infinite graph, or one using auxiliary sites,
	does not suffice.
	
	\subsection{Coefficient computation and the Patel--Regts consequence}
	
	For a polynomial $p(H,z)=\prod_i(1-z/\zeta_i)$ with
	$p(H,0)=1$, its inverse power sums are
	$s_j(H)=\sum_i\zeta_i^{-j}$; equivalently,
	$[z^j]\log p(H,z)=-s_j(H)/j$.
	For every fixed $C$, graph-degree bound, and effective BIGCP, Patel and Regts
	compute the first $m=C\log(n/\varepsilon)$ such sums, and hence the first
	$m$ logarithmic coefficients, in time polynomial in $n/\varepsilon$
	\cite{patel-regts}. Multiplicativity restricts a logarithmic coefficient of
	order~$j$ to connected induced subgraphs with at most $\alpha j$ vertices.
	In a graph of maximum degree $\Delta$, the number of connected
	vertex sets of size at most $\alpha m$ containing a specified root is
	$\exp(O_\Delta(m))$; multiplying by the $n$ possible roots gives
	$n\exp(O_\Delta(m))$. For $m=O(\log(n/\varepsilon))$, this is polynomial in
	$n/\varepsilon$.
	
	Definition~\ref{def:algorithmic-bigcp} makes each queried weight exactly
	computable in polynomial time with polynomial bit length, and only
	polynomially many weights are queried. Let $Q$ be the product
	of their denominators. Every product used up to order~$m$ has denominator
	dividing $Q^m$, while the standard Newton/logarithm recurrences divide only
	by integers at most~$m$; hence a common denominator divides $Q^m m!$.
	Because $m=O(\log(n/\varepsilon))$, its bit length and those of all
	intermediate numerators remain polynomial.
	
	Once Theorem~\ref{thm:general-approximation} returns an interior
	certificate $|z|<t<R$, the deterministic approximation of
	$p(G[U],z)$ is exactly the Patel--Regts zero-free-disk algorithm. We invoke
	their theorem rather than repeat its Taylor-tail and numerical-evaluation
	proof.

	For matchings, the approximation extends to a slit plane by combining
    two results of Patel and Regts. Let $G$ be a fixed bounded-degree graph
    with an edge, and write $R=\lambda_c^{\MD}(G)$. For every fixed
    polynomial-time computable $z\in\C\setminus(-\infty,-R]$, there is a
    deterministic FPTAS for $Z_H^{\MD}(z)$, uniformly over the finite induced
    subgraphs $H$ of $G$. Indeed, the matching polynomial of $H$ is the
    independence polynomial of its line graph $L(H)$, which is claw-free
    and has bounded degree. Thus
    \cite[Theorem~1.2]{patel-regts} applies whenever $z\notin(-\infty,0)$.
    For the remaining interval $-R<z<0$, choose $|z|<t<R$. Every
    $Z_H^{\MD}$ is zero-free on $|w|<t$, so the disk approximation
    \cite[Corollary~2.3 and Theorem~3.1]{patel-regts} applies.
    In both cases the running time is
    $(|V(H)|/\varepsilon)^{O(1)}$, with the exponent allowed to depend
    on the fixed degree bound, $z$, and the chosen zero-free margin,
    but not on $H$ or $\varepsilon$. This slit-plane approximation
    guarantee therefore follows from existing algorithms.
	
	% ===== APPENDIX: app_filters.tex =====
	\section{Filters that retain local deletion information}
	\label{app:general-filters}
	
	The memory hierarchy retains a fixed number of recent departures. A second
	relaxation retains information while the history stays inside a chosen
	set of sites, and forgets it on leaving that set. This gives finite
	certificates adapted to particular local structures. For general deletion
	representations, the activation support of an option must still be tested
	in full, even when a filter contains only part of that support.
	
	\subsection{Projected departures and finite profiles}
	
	Fix a set $U\subseteq V$ of sites and a family $\cF$ of finite subsets
	of $U$. The set $U$ may be infinite; the finite-presentation statement below assumes
	that it is finite. All options, orders, and departure sets are inherited
	from the representation.
	
	\begin{definition}[Filtered histories]\label{def:general-filters}
		For a tagged history $h$ and $S\in\cF$, let $b_S(h)$ be its longest
		terminal block whose endpoint sites all lie in $S$, or $\bot$ if its
		current endpoint lies outside $S$. If $b_S(h)\ne\bot$, let
		$B_S(h)$ be the union of
		$\mathcal D(v,a,u)\cap S$ over moves $(v,a,u)$ within this block
		of $h$.
		An inactive component $b_S(h)=\bot$ and an active one-site block both contribute the empty set. Put
		\begin{equation}\label{eq:general-filter-forbidden}
			B_{\cF}(h)=\bigcup_{S\in\cF}B_S(h).
		\end{equation}
		One-site histories are filtered. At a filtered history ending at $v$,
		an option is available if
		$A_{v,a}\subseteq U\setminus B_{\cF}(h)$, and its factors are the
		sites
		\[
		u\in(D_{v,a}\cap U)\setminus(\{v\}\cup B_{\cF}(h)).
		\]
		Each such factor gives the filtered child $h\cdot(v,a,u)$.
	\end{definition}
	
	On a move from $v$ to $u$, a component with $v,u\in S$ extends its
	tagged block and adds $\mathcal D(v,a,u)\cap S$ to its forbidden set. A component with
	$u\notin S$ becomes inactive. If $v\notin S$ and $u\in S$, it starts
	the one-site block $(u)$, with empty forbidden set. In particular, the
	departure associated with entering a filter is not retained by that
	filter. These rules show directly how to update the profile
	\begin{equation}\label{eq:general-filter-profile}
		\operatorname{prof}_{\cF}(h)
		=\bigl(v_h,(b_S(h))_{S\in\cF}\bigr).
	\end{equation}
	
	The filtered row is
	\begin{equation}\label{eq:general-filter-update}
		\Phi^{\cF,U}_{\mathbf p,h}(x)=
		\sum_{\substack{a\in\cA(v)\\
				A_{v,a}\subseteq U\setminus B_{\cF}(h)}}
		c_{v,a}p_{\tau(v,a)}
		\prod_{\substack{u\in(D_{v,a}\cap U)\setminus\{v\}\\
				u\notin B_{\cF}(h)}}
		(1-x_{h\cdot(v,a,u)})^{-1},\qquad v=v_h.
	\end{equation}
	As before, empty products and repeated factor types are retained.
	
	\begin{lemma}[Exact histories and finite filter presentations]
		\label{lem:general-filter-presentation}
		Every exact history is filtered. At an exact history the filtered row
		contains every exact option and all its exact factor occurrences.
		If $U$ is finite, the reachable profiles form a finite grouped
		presentation of the filtered trees. More precisely, put
		\[
		b=\max\bigl(\{1\}\cup\{|S|:S\in\cF\}\bigr),\qquad
		d=\max\left(\{1\}\cup
		\left\{\sum_{a:A_{v,a}\subseteq U}
		|(D_{v,a}\cap U)\setminus\{v\}|:v\in U\right\}\right).
		\]
		There are at most $|U|\sum_{j=0}^{b-1}d^j$ profiles. They can be
		constructed by enumerating reachable profiles and their legal tagged
		extensions.
	\end{lemma}
	
	\begin{proof}
		Every projected departure retained in $B_{\cF}(h)$ comes from a move
		of $h$, so
		\begin{equation}\label{eq:general-filter-deletion-inclusion}
			B_{\cF}(h)\subseteq B(h).
		\end{equation}
		An exact option has $A_{v,a}\subseteq U\setminus B(h)$, and every
		one of its exact factors also avoids $B(h)$. Thus it survives the
		filtered tests. Induction on the length of the history gives the first
		assertions. Notice also that the endpoint of any filtered history is
		outside $B_{\cF}(h)$: it avoided the previous forbidden set, and a new
		projected departure does not contain the chosen child.
		
		An active block cannot revisit a site. Once a site in $S$ has been
		departed, its departure set contains that site, and the component keeps
		it forbidden until the history leaves $S$. Hence every active block
		has at most $|S|$ sites. The profile is therefore determined by a
		terminal suffix of at most $b-1$ moves. Truncating to this suffix
		preserves every active block, since a block crossing the truncation
		point would have more than $b$ sites. The truncated history is itself
		filtered: discarding a prefix only removes retained departures.
		Counting possible tagged suffixes gives the stated bound.
		
		The profile determines $B_{\cF}(h)$, all available options and factors,
		and the successor profile of each tagged extension. Keep one option
		group for each available option and one outgoing occurrence for each
		factor, even if several have the same target profile. Starting from
		the one-site profiles and applying these rules gives a terminating
		enumeration. Induction on continuation length identifies its grouped
		unfolding with the filtered computation tree from each startup state.
	\end{proof}
	
	If $U$ is infinite, a finite orbit presentation also exists if filter
	sizes are uniformly bounded and a group preserving $U$, the
	representation, and the filter family has finitely many site orbits.
	Indeed, a profile is still determined by a suffix of at most $b-1$
	moves, where $b\ge1$ bounds the filter sizes, and this map is equivariant.
	The finite-suffix argument in
	Proposition~\ref{prop:general-finite-presentation} therefore gives
	finitely many profile orbits. Their grouped rows retain all options
	and factor occurrences. This applies at uniform, or group-invariant,
	moduli; it does not assert effective construction of the presentation.
	
	\begin{theorem}[Filter certificates]\label{thm:general-filter-soundness}
		Suppose that the filtered trees in $U$ from all roots admit numbers
		$0\le x_h<1$ satisfying
		\begin{equation}\label{eq:general-filter-certificate}
			\Phi^{\cF,U}_{\mathbf p,h}(x)\le x_h.
		\end{equation}
		Then $Z_W(\mathbf z)\ne0$ for every finite $W\subseteq U$ and every
		$|z_\tau|\le p_\tau$. In particular, a supersolution on a finite
		profile presentation is such a certificate.
		
		Adding filters preserves every existing certificate. For finite $U$,
		the single filter $\cF=\{U\}$ gives the exact computation, so the
		supremum of its certified uniform radii is $R_U$.
	\end{theorem}
	
	\begin{proof}
		By Lemma~\ref{lem:general-filter-presentation}, the exact trees embed
		in the filtered computation with all their options and factors.
		Restrict the supersolution and apply
		Corollary~\ref{cor:general-restriction-monotonicity}. A profile vector
		lifts to the filtered trees by assigning its value to every occurrence
		of that profile.
		
		If $\cF\subseteq\cF'$, then
		$B_{\cF}(h)\subseteq B_{\cF'}(h)$ at every common history.
		Thus the stronger filters only remove options and factors, and a
		certificate restricts to them. For a finite profile vector, pull back
		along the map forgetting the extra components. When $\cF=\{U\}$,
		the sole active block is the whole history and its forbidden set is
		$B(h)\cap U$. Both the option and factor tests are therefore exact.
		The final assertion follows from
		Theorem~\ref{thm:general-finite-criterion}.
	\end{proof}
	
	The full activation test in Definition~\ref{def:general-filters} is
	essential to the comparison. An option need not be supported inside
	a filter which remembers part of its deletion. The filter remembers
	projected departures; availability remains a test of $A_{v,a}$ in
	the residual of~$U$.
	
	\subsection{The graph filters}
	
	For independent sets and matchings, this construction has the original
	vertex-set interpretation. A graph walk is filtered precisely when
	every contiguous block lying in $S\in\cF$ is an exact walk in the
	induced graph $G[S]$, with the restricted local orders for independent
	sets.
	
	To see this, in the independent-set representation the activation
	support is $\{v\}$, so it survives because the current endpoint is
	not forbidden. The departure for a step $v\to u$, projected to $S$,
	is
	\[
	\bigl(\{v\}\cup\{w\in N_G(v):w\prec_v u\}\bigr)\cap S,
	\]
	exactly the departure in $G[S]$ when $v,u\in S$. In the matching
	representation an option has $A_{v,a}=D_{v,a}=\{v,u\}$.
	Its availability test is just $u\notin B_{\cF}(h)$, and its departure
	is $\{v\}$. Thus, in either model, an extension staying inside a
	filter is tested against exactly the departures in its active block.
	Leaving a filter imposes no restriction from that component, and
	entering starts a fresh block. This is equivalent to exactness of
	every contained contiguous block.
	
	Singleton filters retain no departures and give the memory-zero
	inequalities. For independent sets these are the asymmetric
	Lov\'asz Local Lemma. Edge filters accept precisely the
	nonbacktracking walks: within a two-vertex edge set, the only forbidden
	extension is an immediate reversal. With one startup state per vertex
	and one state per oriented edge, the independent-set inequalities are
	\[
	p_v\le x_v\prod_{u\in N(v)}(1-x_{v\to u}),\qquad
	p_u\le x_{v\to u}
	\prod_{w\in N(u)\setminus\{v\}}(1-x_{u\to w}).
	\]
	This recovers the nonbacktracking Local Lemma of
	Achlioptas--Zampetakis~\cite{achlioptas-zampetakis-icalp}.
	Independent-set memory one additionally retains the ordered neighbor
	deletions. More generally, filters indexed by connected sets of a
	given size impose conditions within those sets, rather than all
	segments of a given length; they do not define the memory hierarchy.

	\section{Details of the applications}
	\label{app:applications}
	
	We verify the representations of Section~\ref{sec:intro}, derive their
	first memory levels, and prove the statements about independent sets and
	matchings made there. We then treat matchings in the cut plane, the other
	examples, and the scope examples of Section~\ref{sec:effectivity}.
	
	Let $G=(V,E)$ be a finite or countable locally finite simple graph. Write
	$N_G(v)$ for the neighbors of $v$ and $N_G[v]=N_G(v)\cup\{v\}$. Every
	finite region $U\subseteq V$ carries the induced graph $G[U]$. A
	symmetry used to obtain finite presentations must preserve the local
	orders as well as the underlying graph. A bounded-degree quasi-transitive
	graph means a graph on which some automorphism group has finitely many
	vertex orbits. For a representation with ordered multi-factor options,
	we require the stronger corresponding property for all the ordered data.
	
	\subsection{Independent sets}
	\label{sec:independent-sets}
	
	An independent set contains no adjacent pair of vertices. Its generating
	polynomial is
	\begin{equation}\label{eq:ind-polynomial}
		\operatorname{Ind}_{G[U]}(\mathbf z)
		=\sum_{\substack{I\subseteq U\\I\text{ independent}}}
		\prod_{v\in I}z_v.
	\end{equation}
	Separating independent sets according to whether they contain $v$ gives
	\begin{equation}\label{eq:ind-deletion}
		\operatorname{Ind}_{G[U]}(\mathbf z)
		=\operatorname{Ind}_{G[U\setminus\{v\}]}(\mathbf z)
		+z_v\operatorname{Ind}_{G[U\setminus N_G[v]]}(\mathbf z).
	\end{equation}
	Thus there is one option at $v$, with
	\[
	A_v=\{v\},\qquad D_v=N_G[v],\qquad c_v=1,
	\qquad\tau(v)=v.
	\]
	Fix an order $\prec_v$ on $N_G(v)$, inherited by every restriction.
	The departure $v\to u$ deletes
	\begin{equation}\label{eq:ind-departure}
		\mathcal D^{\HC}(v,u)
		=\{v\}\cup\{w\in N_G(v):w\prec_v u\}.
	\end{equation}
	Besides visited vertices, an exact walk must avoid these earlier,
	\emph{spurned} neighbors, as in the exact Scott--Sokal
	construction~\cite{scott-sokal}. No extra option label is needed here
	because there is only one option at each vertex.
	
	At memory $q$, retain the last $q$ sets in~\eqref{eq:ind-departure}.
	Every neighbor outside their union is a child, and the loss update is
	\begin{equation}\label{eq:F-memory-map}
		(F_{q,\lambda}^{\HC}x)_s
		=\lambda\prod_{s\to t}(1-x_t)^{-1}.
	\end{equation}
	The product is over child occurrences; quotienting by types retains their
	multiplicities. Every certificate at $\lambda>0$ automatically has
	$x_s\ge\lambda>0$. We write
	\[
	\lambda_c^{\HC}(G)=R\bigl((\operatorname{Ind}_{G[U]})_U\bigr),
	\qquad \lambda_q^{\HC}(G,\prec)=R_q(\mathcal R_{\HC,\prec}),
	\]
	and suppress the orders in the second notation when they are fixed.
	The exact radius is independent of these orders; finite levels need not
	be. Appendix~\ref{app:K3-order-dependence} computes a small example.
	
	At memory zero, one state per vertex gives
	\begin{equation}\label{eq:memory-zero-hc}
		x_v\ge\lambda\prod_{u\in N_G(v)}(1-x_u)^{-1}.
	\end{equation}
	Writing $x_v=r_v/(1+r_v)$ for $r_v>0$ turns this into
	\begin{equation}\label{eq:asymmetric-lll-form}
		\lambda\le\frac{r_v}{1+r_v}
		\prod_{u\in N_G(v)}\frac1{1+r_u}.
	\end{equation}
	More generally, the same inequality with $p_v$ in place of $\lambda$
	certifies the polydisc with vertex moduli~$p_v$. This is Dobrushin's
	condition~\cite{dobrushin} and, through the Scott--Sokal identification of
	Shearer's region with zero-freeness, the asymmetric Lov\'asz Local
	Lemma~\cite{erdos-lovasz,shearer,scott-sokal}. Increasing memory retains
	more of the exact deletion history while using the same one-step formula.
	
	\subsection{Matchings}
	\label{sec:matchings}
	
	A matching is a set of pairwise vertex-disjoint edges. Its generating
	polynomial is
	\begin{equation}\label{eq:match-polynomial}
		\operatorname{Match}_{G[U]}(\mathbf z)
		=\sum_{\substack{M\subseteq E(G[U])\\M\text{ a matching}}}
		\prod_{e\in M}z_e.
	\end{equation}
	Separating the unmatched root from the choice of its matching edge gives
	\begin{equation}\label{eq:match-deletion}
		\operatorname{Match}_{G[U]}(\mathbf z)
		=\operatorname{Match}_{G[U\setminus\{v\}]}(\mathbf z)
		+\sum_{u\in N_G(v)\cap U}
		z_{\{v,u\}}
		\operatorname{Match}_{G[U\setminus\{v,u\}]}(\mathbf z).
	\end{equation}
	An option is an incident edge $e=\{v,u\}$, with
	\[
	A_{v,e}=D_{v,e}=e,\qquad c_{v,e}=1,
	\qquad\tau(v,e)=e.
	\]
	Each option has one factor, so no local order is needed and
	$\mathcal D^{\MD}(v,u)=\{v\}$. Exact histories are ordinary
	self-avoiding walks. Their memory-$q$ relaxation forbids the last $q$
	departed vertices and has update
	\begin{equation}\label{eq:F-matching-memory-map}
		(F_{q,\lambda}^{\MD}x)_s
		=\lambda\sum_{s\to t}(1-x_t)^{-1}.
	\end{equation}
	Define $\lambda_c^{\MD}(G)$ and $\lambda_q^{\MD}(G)$ from the matching
	family and this representation, respectively, just as above. A
	quasi-transitive graph has finite presentations at every level.
	
	For $\lambda>0$, set $\kappa=\lambda^{-1/2}$ and
	$d_s=\kappa(1-x_s)$. The certificate takes the equivalent pivot form
	\begin{equation}\label{eq:matching-loss-pivot-certificate}
		F_{q,\lambda}^{\MD}(x)\le x
		\quad\Longleftrightarrow\quad
		d_s+\sum_{s\to t}d_t^{-1}\le\kappa
		\quad\text{for every }s.
	\end{equation}
	Every pivot is positive. Conversely, a positive vector satisfying the
	right-hand side automatically has $d_s\le\kappa$, so it yields
	$0\le x_s<1$. Terminal states may have zero loss and pivot~$\kappa$.
	This is an exact change of coordinates, including such states.
	
	At memory one, full-length states are oriented edges and the next step
	cannot immediately return to the vertex just left. The inequalities are
	\begin{align}
		d_{v\to u}+\sum_{w\in N_G(u)\setminus\{v\}}d_{u\to w}^{-1}
		&\le\kappa,\label{eq:nonbacktracking-pivot}\\
		d_v+\sum_{u\in N_G(v)}d_{v\to u}^{-1}
		&\le\kappa.\label{eq:nonbacktracking-startup-pivot}
	\end{align}
	The second line is the startup condition and cannot be omitted. If the
	maximum degree is $\Delta\ge2$ and $\kappa>2\sqrt{\Delta-1}$, let $r$ be
	the larger positive solution of $r+(\Delta-1)/r=\kappa$. Set
	$d_{v\to u}=r$ and $d_v=\kappa-\deg(v)/r$. Since
	$r>\sqrt{\Delta-1}\ge1$,
	\[
	d_v\ge\kappa-\Delta/r=(r^2-1)/r>0.
	\]
	Both inequalities hold. Taking the supremum of the certified activities
	therefore recovers
	\begin{equation}\label{eq:HL-first-rung}
		\lambda_1^{\MD}(G)\ge\frac1{4(\Delta-1)},
	\end{equation}
	the Heilmann--Lieb maximum-degree bound~\cite{heilmann-lieb}.
	For maximum degree at most one, memory one is exact, with radius one when
	an edge is present. Edge-dependent pivots can improve the uniform bound
	on irregular graphs.
	
	\subsection{Completeness of the two walk hierarchies}
	
	The preceding identifications include the states, the departure sets, the
	option tests, and every factor in the update. Thus they recover the
	original walk hierarchies, rather than only a bound from a different
	representation of the same polynomials.
	
	\begin{corollary}[The two walk hierarchies]\label{cor:original-models}
		For $\mathsf m\in\{\HC,\MD\}$ and a graph $G$ with a vertex, respectively
		an edge, the certified radii increase to $R=\lambda_c^{\mathsf m}(G)\le1$,
		and for every $q\ge1$,
		\begin{equation}\label{eq:models-common-rate}
			\max\{0,R-1/q\}\le\lambda_q^{\mathsf m}(G)\le R,
			\qquad
			0\le R-\lambda_q^{\mathsf m}(G)
			\le\frac1q.
		\end{equation}
		Every level is finite for matchings on quasi-transitive graphs, and for
		independent sets when a group of automorphisms preserving the local
		orders has finitely many vertex orbits, as for translation-invariant
		orders on lattices.
	\end{corollary}
	
	\begin{proof}[Proof of Corollary~\ref{cor:original-models}]
		Both representations have $c_*=1$, so the convergence and quantitative
		estimates follow from Theorem~\ref{deletion-completeness}. A single vertex
		for independent sets, or a single edge for matchings, has radius one,
		giving $R\le1$ in every nontrivial case. Proposition~\ref{prop:general-finite-presentation}(c)
		gives the finite-presentation assertions; for matchings every local order
		is trivial, since each deletion support has one site besides the root.
        For independent sets, Proposition~\ref{prop:general-finite-presentation}(c)
applies when a group preserving the neighbor orders has finitely many
vertex orbits. Proposition~\ref{prop:periodic-effective-presentation}
constructs the presentations from finite translation data on periodic
graphs.
	\end{proof}

\begin{proof}[Proof of Theorem~\ref{cor:intro-applications}]
Corollary~\ref{cor:original-models} gives convergence and the $1/q$ bound.
Theorem~\ref{thm:quadratic}, proved in Appendix~\ref{sec:general-quadratic-refinement},
gives the $\pi^2/(q+1)^2$ bound, and
Proposition~\ref{prop:cycle-rate} proves worst-case optimality of its order.
Theorem~\ref{thm:general-memory-soundness} makes every certificate valid
on every finite region, also at nonuniform moduli. Shearer's theorem in
the form of Scott and Sokal~\cite{shearer,scott-sokal} then gives the
avoidance guarantee. Memory zero is~\eqref{eq:asymmetric-lll-form}.
\end{proof}
	
	The common completeness statement follows from the deletion
	representation. Appendix~\ref{sec:general-quadratic-refinement}
	improves the additive error to $\pi^2/(q+1)^2$ for both models.

\subsection{Induced matchings}

An induced matching either leaves $v$ unmatched or uses a unique edge
$vu$. In the latter case all remaining edges avoid $N[v]\cup N[u]$,
and every induced matching in the remaining induced subgraph is allowed.
Thus
\[
Z_U=Z_{U-v}+\sum_{u\in N(v)\cap U}z_{vu}
Z_{U\setminus(N[v]\cup N[u])}.
\]
This verifies Definition~\ref{deletion-definition} with
$A_{v,vu}=\{v,u\}$, $D_{v,vu}=N[v]\cup N[u]$, and coefficient one.

\subsection{Hypergraph matchings}
	\label{sec:hypergraph-matchings}
	
	Let $\mathcal H=(V,\mathcal E)$ be a hypergraph with nonempty finite
	hyperedges, each site incident to finitely many of them. Its matching
	polynomial sums $\prod_{e\in M}z_e$ over pairwise disjoint hyperedges.
	On a finite region, retain precisely the hyperedges contained in that
	region. At a root $v$, the alternatives are to leave $v$ uncovered or to
	choose one of its incident hyperedges. Hence
	\[
	Z_U(\mathbf z)=Z_{U\setminus\{v\}}(\mathbf z)
	+\sum_{\substack{e\ni v\\e\subseteq U}}z_eZ_{U\setminus e}(\mathbf z).
	\]
	Take $A_{v,e}=D_{v,e}=e$, $c_{v,e}=1$, and $\tau(v,e)=e$, with fixed
	orders on $e\setminus\{v\}$. The update is a sum of reciprocal products
	with $|e|-1$ factors per available edge. A singleton edge contributes an
	empty product.
	
	Here the tag $(v,e,u)$ and the test on the whole activation support are
	essential. Different hyperedges can give the same next site~$u$, but
	different deletions and different groups of factors. An edge is available
	only when all of its sites survive. Theorem~\ref{deletion-completeness}
	applies directly, with $c_*=1$. Bounded edge size and incidence degree give
	uniformly bounded local data; finitely many types preserving the orders
	give finite presentations.
	
	\subsection{Clique packings and efficient coefficients}
	\label{sec:clique-packings}
	
	Fix an integer $r\ge3$. Let $C_G^{(r)}(z)$ count collections of
	vertex-disjoint $r$-cliques, with one factor~$z$ per clique. The hypergraph
	of $r$-cliques gives
	\begin{equation}\label{deletion-clique-identity}
		C_G^{(r)}(z)=C_{G-v}^{(r)}(z)
		+z\sum_{\substack{C\ni v\\G[C]\cong K_r}}C_{G-C}^{(r)}(z).
	\end{equation}
	The multivariate version assigns a separate label to each clique.
	Bounded graph degree bounds the number of options at a site, so
	Theorem~\ref{deletion-completeness} gives a complete hierarchy on the
	original vertex set.
	
	Every activation support has size $r$, each option lies in one graph
	component, and all options on an $n$-vertex graph can be listed in
	$n^{O(r)}$ time. Corollary~\ref{cor:deletion-bigcp} therefore makes this
	an effective bounded induced graph counting polynomial with $\alpha=r$.
	Its coefficient weights have a concrete form: if
	$\operatorname{pm}_r(H)$ counts partitions of $V(H)$ into $r$-cliques
	and $\operatorname{ind}(H,G)$ counts induced copies, then
	\begin{equation}\label{deletion-clique-bigcp}
		[z^k]C_G^{(r)}(z)
		=\sum_{\substack{H\\|V(H)|=rk}}
		\operatorname{pm}_r(H)\operatorname{ind}(H,G).
	\end{equation}
	Indeed, every packing has a unique union of $rk$ vertices.
	
	\begin{example}[Nonreal roots]\label{deletion-nonreal-example}
		Attach a pendant triangle at each vertex of a central triangle, using six
		distinct new vertices. Its four triangles have packing polynomial
		$(1+z)^3+z$. Substituting $y=z+1$ gives $y^3+y-1$, whose discriminant is
		$-31$. Two roots are nonreal. This does not contradict negative-diagonal
		extremality: Proposition~\ref{prop:general-finite-radius} still places a
	zero of minimum modulus on the negative real axis. The point is only that
	the remaining zeros need not be real. Independence polynomials likewise
	can have nonreal zeros; for example, the claw has polynomial
	$1+4z+3z^2+z^3$, with a nonreal conjugate pair. Completeness of the direct deletion
		hierarchy therefore does not rely on real-rootedness.
	\end{example}
	
	For each finite instance, a packing polynomial agrees with the
	independent-set polynomial of its conflict graph. That hierarchy uses
	cliques as sites, whereas the direct hierarchy here uses the original
	vertices and their tagged deletion supports. Their histories and fixed
	memory levels need not coincide.
	
	\subsection{Verification of the scope examples}
	\label{app:scope-examples}
	
	For multiplicative graph polynomials, rational deletion data of bounded
	activation size, constructible in exponential time on every finite graph,
	imply the Patel--Regts coefficient condition
	(Corollary~\ref{cor:deletion-bigcp}). Without a uniform activation bound,
	neither condition implies the other.
	
	First, consider the triangle-free induced-subset polynomial
	\begin{equation}\label{deletion-triangle-free-polynomial}
		T_G(z)=\sum_{\substack{S\subseteq V(G)\\G[S]\text{ has no triangle}}}
		z^{|S|}.
	\end{equation}
	It is multiplicative and is a bounded induced graph counting polynomial
	with $\alpha=1$: the coefficient weight at order~$k$ is one for a
	triangle-free graph on $k$ vertices and zero otherwise. These weights are
	efficiently computable.
	
	But $T_{K_3}(z)=1+3z+3z^2$ has discriminant $-3$ and no real zero.
	Proposition~\ref{prop:general-finite-radius} therefore excludes it as the
	uniform diagonal of any nonconstant finite member of our class. Thus even
	nonnegative coefficients and efficiently computable induced-subgraph
	weights do not imply a positive deletion representation.
	
	Conversely, let $C_G(z)$ count collections of vertex-disjoint simple
	cycles, with one factor $z$ per cycle. It is multiplicative and has our
	deletion identity on every finite graph: the options at $v$ are the cycles
	$\gamma$ containing it, with
	$A_{v,\gamma}=D_{v,\gamma}=V(\gamma)$ and $c_{v,\gamma}=1$.
	Its first coefficient is one on $C_n$ and zero on every proper induced
	subgraph. By M\"obius inversion, its induced-count weight on $C_n$ is
	therefore one for every $n$; see~\eqref{eq:deletion-intrinsic-graph-weight}.
	No fixed support bound is possible, even on graphs of maximum degree two.
	
	On a single infinite graph, a disjoint union of cycles of unbounded
	lengths gives an example with one finite option per site and unbounded
	activation sizes. It has infinitely many site types, since finitely many
	site types with finitely many options each would bound activation sizes.
	
	% ===== APPENDIX: app_quadratic_memory.tex =====
	\section{A quadratic refinement for all deletion representations}
	\label{sec:general-quadratic-refinement}
	
	The unweighted geometric average in
	Lemma~\ref{lem:geometric-suffix-averaging} gives the $O(q^{-1})$ rate
	of Theorem~\ref{deletion-completeness}. Here we choose nonuniform weights
	to obtain an $O(q^{-2})$ rate for the entire class.
	
	Let $\mathcal R$ be a positive local deletion representation of $\mathcal Z$ in the
	sense of Definition~\ref{deletion-definition}. Every row has finitely many options, every deletion
	support is finite, and all option coefficients satisfy $c_{v,a}\ge c_*>0$.
	The site set and the memory-state sets may be infinite. Write
	$R=R(\mathcal Z)$ and $R_q=R_q(\mathcal R)$.

We prove Theorem~\ref{thm:quadratic}. Throughout this appendix,
$\theta_q=\pi/(q+1)$ and $d_q=2(1-\cos\theta_q)$.

	\subsection{Two elementary inequalities}
	
	\begin{lemma}[Geometric interpolation of residuals]\label{lem:holder}
		Let $F$ have rows of the form
		\[
		F_s(x)=\sum_{a\in\mathcal A_s}t_{s,a}
		\prod_{u\in C(s,a)}(1-x_u)^{-1},\qquad t_{s,a}>0,
		\]
		where the option set and the factor multisets in each row are finite.
		Take $Y^{(1)},\ldots,Y^{(q)}\in[0,b]^S$ with $b<1$, and positive
		weights $w_1,\ldots,w_q$ summing to one. Define $x$ by
		\begin{equation}\label{eq:residual-average}
			1-x_s=\prod_{j=1}^q(1-Y_s^{(j)})^{w_j}.
		\end{equation}
		Then $0\le x_s\le b$ and, at every nonzero row,
		\begin{equation}\label{eq:holder-result}
			F_s(x)\le\prod_{j=1}^q F_s(Y^{(j)})^{w_j}.
		\end{equation}
		Zero rows satisfy $F_s(x)=0$.
	\end{lemma}
	
	\begin{proof}
		The bound on $x$ follows since each residual lies in $[1-b,1]$.
		For an option $a$, put
		\[
		T_{a,j}=t_{s,a}\prod_{u\in C(s,a)}(1-Y_u^{(j)})^{-1}.
		\]
		Because $\sum_jw_j=1$, substitution into the row and generalized
		H\"older give
		\[
		F_s(x)=\sum_a\prod_jT_{a,j}^{w_j}
		\le\prod_j\left(\sum_aT_{a,j}\right)^{w_j}.
		\]
		This is \eqref{eq:holder-result}. Empty factor products and repeated
		factors obey the same calculation. No bound on the number of factors
		enters the inequality.
	\end{proof}
	
	For a probability vector $\alpha$ on a finite index set, write
	\[
	\operatorname{GM}_\alpha(z)=\prod_i z_i^{\alpha_i},
	\]
	omitting factors whose exponent is zero and interpreting boundary values
	by continuity.
	
	\begin{lemma}[Two weighted geometric means]\label{lem:gm}
		Let $\alpha,\beta$ be probability vectors on the same finite index set.
		For every $z\in[0,1]^I$,
		\begin{align}
			\operatorname{GM}_\alpha(z)+\operatorname{GM}_\beta(1-z)
			&\le 1+\frac12\sum_{i:\,\alpha_i+\beta_i>0}
			\frac{(\alpha_i-\beta_i)^2}{\alpha_i+\beta_i}
			\label{eq:gm-sharp}\\
			&\le 1+\sum_i(\sqrt{\alpha_i}-\sqrt{\beta_i})^2.
			\label{eq:gm-hellinger}
		\end{align}
	\end{lemma}
	
	\begin{proof}
		The idea is to bound the two geometric means by arithmetic means with
		the \emph{same} weights. Their sum will then simplify because
		$z_i+(1-z_i)=1$. We use the midpoint weights
		\[
		\mu_i=\frac{\alpha_i+\beta_i}{2},\qquad \sum_i\mu_i=1.
		\]
		Indices with $\alpha_i=\beta_i=0$ contribute to neither geometric mean
		and may be discarded. Thus $\mu_i>0$ at every remaining index.
		We first prove the result for $0<z_i<1$; the endpoints follow by
		continuity.
		
		\medskip
		\noindent We begin by computing the cost of changing to the midpoint weights.
		We will need the two quantities $\sum_i\alpha_i^2/\mu_i$ and
		$\sum_i\beta_i^2/\mu_i$. To compute the first one, write
		$\alpha_i=\mu_i+(\alpha_i-\mu_i)$ and expand:
		\begin{align*}
			\sum_i\frac{\alpha_i^2}{\mu_i}
			&=\sum_i\left(\mu_i+2(\alpha_i-\mu_i)
			+\frac{(\alpha_i-\mu_i)^2}{\mu_i}\right)\\
			&=1+\sum_i\frac{(\alpha_i-\mu_i)^2}{\mu_i}\\
			&=1+\frac12\sum_i
			\frac{(\alpha_i-\beta_i)^2}{\alpha_i+\beta_i}.
		\end{align*}
		In the second line we used $\sum_i\alpha_i=\sum_i\mu_i=1$; in the
		third line we used $\alpha_i-\mu_i=(\alpha_i-\beta_i)/2$.
		Since $\beta_i-\mu_i=-(\alpha_i-\mu_i)$, the same calculation gives
		exactly the same value for $\sum_i\beta_i^2/\mu_i$. Denote this common
		value by $K$:
		\begin{equation}\label{eq:K}
			K=\sum_i\frac{\alpha_i^2}{\mu_i}
			=\sum_i\frac{\beta_i^2}{\mu_i}
			=1+\frac12\sum_i
			\frac{(\alpha_i-\beta_i)^2}{\alpha_i+\beta_i}.
		\end{equation}
		
		\medskip
		\noindent Next, we bound each geometric mean using these common weights.
		Apply weighted AM--GM to the numbers $\sqrt{z_i}$ with weights
		$\alpha_i$:
		\[
		\prod_i(\sqrt{z_i})^{\alpha_i}
		\le\sum_i\alpha_i\sqrt{z_i}.
		\]
		Squaring both sides gives
		\[
		\operatorname{GM}_\alpha(z)
		\le\left(\sum_i\alpha_i\sqrt{z_i}\right)^2.
		\]
		Next, insert $\sqrt{\mu_i}$ into the sum and apply Cauchy--Schwarz:
		\begin{align*}
			\left(\sum_i\alpha_i\sqrt{z_i}\right)^2
			&=\left(\sum_i\frac{\alpha_i}{\sqrt{\mu_i}}
			\sqrt{\mu_i z_i}\right)^2\\
			&\le\left(\sum_i\frac{\alpha_i^2}{\mu_i}\right)
			\left(\sum_i\mu_i z_i\right)
			=K\sum_i\mu_i z_i.
		\end{align*}
		Thus $\operatorname{GM}_\alpha(z)\le K\sum_i\mu_i z_i$.
		Repeating these two inequalities with $\beta_i$ in place of $\alpha_i$
		and $1-z_i$ in place of $z_i$ gives
		\[
		\operatorname{GM}_\beta(1-z)\le K\sum_i\mu_i(1-z_i).
		\]
		The constant is the same $K$ by Step~1.
		
		\medskip
		\noindent Adding the two bounds, the dependence on $z$ cancels:
		\[
		\operatorname{GM}_\alpha(z)+\operatorname{GM}_\beta(1-z)
		\le K\sum_i\mu_i\bigl(z_i+(1-z_i)\bigr)
		=K.
		\]
		Substituting \eqref{eq:K} proves \eqref{eq:gm-sharp}.
		
		\medskip
		\noindent Finally, for \eqref{eq:gm-hellinger}, for each index, factor
		$\alpha_i-\beta_i=(\sqrt{\alpha_i}-\sqrt{\beta_i})
		(\sqrt{\alpha_i}+\sqrt{\beta_i})$ to obtain
		\[
		\frac12\frac{(\alpha_i-\beta_i)^2}{\alpha_i+\beta_i}
		=(\sqrt{\alpha_i}-\sqrt{\beta_i})^2
		\frac{(\sqrt{\alpha_i}+\sqrt{\beta_i})^2}
		{2(\alpha_i+\beta_i)}.
		\]
		The last fraction is at most one, since
		\[
		(\sqrt{\alpha_i}+\sqrt{\beta_i})^2
		=\alpha_i+\beta_i+2\sqrt{\alpha_i\beta_i}
		\le2(\alpha_i+\beta_i).
		\]
		Summing this termwise bound proves \eqref{eq:gm-hellinger}.
		Finally, both geometric means are continuous in $z\in[0,1]^I$
		with the stated convention for zero exponents, so the proof also covers
		$z_i=0$ and $z_i=1$.
	\end{proof}
	
	\subsection{Sine weights and the memory certificate}
	
	Fix $q\ge1$. The two products in the certificate argument use the
	same weights on suffix lengths $0,\ldots,q-1$ and $1,\ldots,q$,
	respectively. Given nonnegative weights $w_1,\ldots,w_q$ summing to
	one, extend them by $w_0=w_{q+1}=0$ and define probability vectors
	indexed by $i=0,\ldots,q$ by
	\[
	\alpha_i=w_{i+1},\qquad \beta_i=w_i.
	\]
	The error term in \eqref{eq:gm-hellinger} is therefore
	\[
	\mathcal E_q(w):=
	\sum_{i=0}^q(\sqrt{\alpha_i}-\sqrt{\beta_i})^2
	=\sum_{i=0}^q(\sqrt{w_{i+1}}-\sqrt{w_i})^2.
	\]
	This is the discrete Dirichlet energy of $v_j=\sqrt{w_j}$, with
	zero boundary values and normalization $\sum_{j=1}^qv_j^2=1$.
	The following lemma derives the optimal weights for this error bound
	from the eigenvectors and eigenvalues of the discrete Dirichlet
	Laplacian.
	
	\begin{lemma}[Optimal weights for the Dirichlet-energy bound]
	\label{lem:optimal-sine-weights}
	Let $q\ge1$ be an integer, put $\theta=\pi/(q+1)$, and set
	$d_q=2(1-\cos\theta)$.
	Then
	\[
	\min_{\substack{w_1,\ldots,w_q\ge0\\ \sum_{j=1}^qw_j=1}}
	\mathcal E_q(w)=d_q,
	\qquad w_0=w_{q+1}=0.
	\]
	The unique minimizing weights are
	\begin{equation}\label{eq:weights}
	w_j=\frac{2}{q+1}\sin^2(j\theta),\qquad 1\le j\le q,
	\qquad w_0=w_{q+1}=0.
	\end{equation}
	These interior weights are positive and sum to one.
	\end{lemma}
	
	\begin{proof}
	For $v=(v_1,\ldots,v_q)\in\mathbb R^q$, put $v_0=v_{q+1}=0$
	and define the discrete Dirichlet Laplacian $L_q$ by
	\[
	(L_qv)_j=2v_j-v_{j-1}-v_{j+1},\qquad 1\le j\le q.
	\]
	Thus $L_q$ is the real symmetric matrix with diagonal entries $2$,
	entries $-1$ immediately above and below the diagonal, and all other
	entries zero. Expanding the squares gives
	\begin{align*}
	\sum_{i=0}^q(v_{i+1}-v_i)^2
	&=2\sum_{j=1}^qv_j^2-2\sum_{j=1}^{q-1}v_jv_{j+1}\\
	&=\sum_{j=1}^qv_j(2v_j-v_{j-1}-v_{j+1})
	=v^{\mathsf T}L_qv.
	\end{align*}
	In particular, the change of variables $v_j=\sqrt{w_j}$ is a
	bijection between the admissible weight vectors and the nonnegative
	vectors $v\in\mathbb R^q$ with $\|v\|_2=1$, and under this
	bijection $\mathcal E_q(w)=v^{\mathsf T}L_qv$.
	
	We next determine the spectrum of $L_q$. For each $k=1,\ldots,q$,
	define $s^{(k)}\in\mathbb R^q$ by
	\[
	s_j^{(k)}=\sin(kj\theta),\qquad 1\le j\le q.
	\]
	These vectors are nonzero because $\sin(k\theta)>0$. Their
	extensions satisfy $s_0^{(k)}=s_{q+1}^{(k)}=0$, since
	$(q+1)\theta=\pi$. The sine addition formula therefore gives,
	including at $j=1$ and $j=q$,
	\begin{align*}
	(L_qs^{(k)})_j
	&=2\sin(kj\theta)-\sin(k(j-1)\theta)-\sin(k(j+1)\theta)\\
	&=\lambda_k s_j^{(k)},
	\end{align*}
	where
	\[
	\lambda_k=2(1-\cos(k\theta)),\qquad 1\le k\le q.
	\]
	Since $k\theta\in(0,\pi)$ increases strictly with $k$ and cosine
	is strictly decreasing on $[0,\pi]$, these eigenvalues satisfy
	$0<\lambda_1<\cdots<\lambda_q$. Symmetry of $L_q$ implies, for $k\ne\ell$,
	\[
	(\lambda_k-\lambda_\ell)
	\langle s^{(k)},s^{(\ell)}\rangle
	=\langle L_qs^{(k)},s^{(\ell)}\rangle
	-\langle s^{(k)},L_qs^{(\ell)}\rangle=0.
	\]
	Thus these $q$ nonzero eigenvectors are mutually orthogonal and form
	a basis of $\mathbb R^q$. After normalization,
	$e^{(k)}=s^{(k)}/\|s^{(k)}\|_2$ is an orthonormal eigenbasis.
	
	Expand any unit vector as $v=\sum_{k=1}^q a_ke^{(k)}$, so that
	$\sum_{k=1}^qa_k^2=1$. Then
	\[
	v^{\mathsf T}L_qv
	=\sum_{k=1}^q\lambda_ka_k^2
	\ge\lambda_1\sum_{k=1}^qa_k^2
	=\lambda_1=d_q.
	\]
	Because the eigenvalues are distinct, equality holds precisely when
	$v=e^{(1)}$ or $v=-e^{(1)}$. Every coordinate of $e^{(1)}$ is
	positive, since $0<j\theta<\pi$ for $1\le j\le q$. Hence
	$e^{(1)}$ is admissible and is the unique nonnegative unit vector
	attaining the minimum.
	
	To normalize this eigenvector explicitly, put
	$r=\exp(2\mathrm{i}\theta)$. Since $r^{q+1}=1$ and $r\ne1$,
	the finite geometric sum gives
	\[
	\sum_{j=0}^qr^j=\frac{1-r^{q+1}}{1-r}=0.
	\]
	Taking real parts yields $\sum_{j=1}^q\cos(2j\theta)=-1$, and
	therefore
	\[
	\|s^{(1)}\|_2^2
	=\sum_{j=1}^q\sin^2(j\theta)
	=\frac q2-\frac12\sum_{j=1}^q\cos(2j\theta)
	=\frac{q+1}{2}.
	\]
	It follows that the unique minimizing vector has coordinates
	\[
	v_j=\sqrt{\frac{2}{q+1}}\sin(j\theta),\qquad 1\le j\le q.
	\]
	Squaring gives~\eqref{eq:weights}, including positivity and total
	mass one. Its energy equals $\lambda_1=d_q$. All the calculations also apply when $q=1$: the adjacent-product
	sum is empty, $L_1=(2)$, $w_1=1$, and $d_1=2$.
	\end{proof}
	
	For the associated
	shifted probability vectors $\alpha$ and $\beta$, the identity
	$2(1-\cos\theta)=4\sin^2(\theta/2)$ and the inequality
	$\sin t\le t$ for $t\ge0$ give
	\begin{equation}\label{eq:dirichlet-energy}
		\sum_{i=0}^q(\sqrt{\alpha_i}-\sqrt{\beta_i})^2
		=\mathcal E_q(w)
		=d_q=4\sin^2\frac{\theta}{2}
		\le\frac{\pi^2}{(q+1)^2}.
	\end{equation}
	Moreover, for every $z=(z_0,\ldots,z_q)\in[0,1]^{q+1}$, apply~\eqref{eq:gm-hellinger} from Lemma~\ref{lem:gm}
	to the probability vectors $\alpha_i=w_{i+1}$ and $\beta_i=w_i$.
	Their geometric means are
	\[
	\operatorname{GM}_\alpha(z)=\prod_{j=1}^qz_{j-1}^{w_j},
	\qquad
	\operatorname{GM}_\beta(1-z)=\prod_{j=1}^q(1-z_j)^{w_j}.
	\]
	Their error is $\mathcal E_q(w)=d_q$, so Lemma~\ref{lem:gm} gives
	\begin{equation}\label{eq:sine-gm-bound}
		\prod_{j=1}^q z_{j-1}^{w_j}
		+\prod_{j=1}^q(1-z_j)^{w_j}
		\le1+d_q.
	\end{equation}
	
	\begin{proof}[Proof of Theorem~\ref{thm:quadratic}]
		If $R=0$, soundness gives $R_q=0$. If $R\le d_q/c_*$,
		\eqref{eq:additive} follows from $0\le R_q\le R$.
		It remains to consider $R>d_q/c_*$.
		
		Fix any
		\[
		0<\lambda<R-\frac{d_q}{c_*}.
		\]
		Choose $\nu$ so that
		\[
		\lambda+\frac{d_q}{c_*}<\nu<R.
		\]
		Use the exact suffix vectors $Y^{(0)},\ldots,Y^{(q)}$ above and the
		weights \eqref{eq:weights}. Define the memory-state vector
		\begin{equation}\label{eq:certificate}
			x_s=1-\prod_{j=1}^q(1-Y_s^{(j)})^{w_j}.
		\end{equation}
		It satisfies $0\le x_s\le\nu/R<1$ uniformly, even on an infinite
		state system.
		
		Fix a state $s$ with a nonzero memory row, and abbreviate
		\[
		A_s=\prod_{j=1}^q(Y_s^{(j-1)})^{w_j},\qquad
		B_s=\prod_{j=1}^q(1-Y_s^{(j)})^{w_j}=1-x_s.
		\]
		Lemma~\ref{lem:holder} and the suffix comparison of Lemma~\ref{lem:suffix-comparison} imply
		\begin{equation}\label{eq:row-bound}
			F_{q,\nu}(x)_s
			\le\prod_{j=1}^qF_{q,\nu}(Y^{(j)})_s^{w_j}
			\le A_s.
		\end{equation}
		Lemmata~\ref{lem:gm} and~\ref{lem:optimal-sine-weights} give Equation~\eqref{eq:sine-gm-bound}, which applied to
		$z_i=Y_s^{(i)}$, gives
		\begin{equation}\label{eq:AplusB}
			A_s+B_s\le1+d_q.
		\end{equation}
		Every suffix retains the available options of $s$ which are at least one, so $Y_s^{(j)} \geq c_*\nu$ for all $0 \leq j \leq q$ gives
		\begin{equation}\label{eq:A-lower}
			A_s\ge\prod_{j=1}^q(c_*\nu)^{w_j}=c_*\nu.
		\end{equation}
		Using linearity in activity, \eqref{eq:row-bound}--\eqref{eq:A-lower}
		now give
		\begin{align*}
			F_{q,\lambda}(x)_s
			&\le\frac{\lambda}{\nu}A_s\\
			&=A_s-\frac{\nu-\lambda}{\nu}A_s\\
			&\le A_s-c_*(\nu-\lambda)\\
			&\le 1-B_s+d_q-c_*(\nu-\lambda)\\
			&=x_s+d_q-c_*(\nu-\lambda)<x_s.
		\end{align*}
		A zero row satisfies $F_{q,\lambda}(x)_s=0\le x_s$.
		Thus $x$ is a certificate at every
		$\lambda<R-d_q/c_*$. Taking the supremum over such $\lambda$ proves
		the lower bound in \eqref{eq:additive}; soundness proves the upper
		bound. Finally $2(1-\cos\theta)\le\theta^2$ proves
		\eqref{eq:additive}, and division by $R$ gives \eqref{eq:relative}.
		
		For finite grouped presentations, Proposition
		\ref{prop:general-finite-presentation} transfers certificate existence
		from the full state system to the grouped system. In particular, the
		vector constructed above need not itself be constant on arbitrary
		grouped types: monotone iteration below it gives the least fixed point,
		which is constant on those types. This completes the proof.
	\end{proof}
	
	We note that all applications of H\"older and Cauchy--Schwarz are finite. Thus neither
	unbounded support sizes across the representation nor infinitely many
	states introduce a limiting argument beyond the canonical exact branch
	of Proposition~\ref{prop:canonical-exact-branch}.
		
	If there are no options, all polynomials are constant, all updates
	vanish, and $R_q=R=+\infty$; the difference $R-R_q$ is not used in that
	case. For nonconstant families with $R=0$ the error is exactly zero.
	
	Together with Proposition~\ref{prop:cycle-rate}, the bound
	\eqref{eq:additive} shows that the uniform order $q^{-2}$ is optimal,
	already for independent sets and matchings on finite graphs.
	
	% ===== APPENDIX: app_computations.tex =====
	\section{Computational examples and certificate data}
	\label{app:computations}
	
	\subsection{History-dependent local orders}
	\label{app:history-dependent-orders}
	
	The fixed orders $\prec_{v,a}$ used above are a convenient special case.
	At an occurrence $h$ ending at $v$, we may instead choose a total order
	$\prec_{h;v,a}$ on $D_{v,a}\setminus\{v\}$ for each option $a$.
	The order is used for all factors of that option at that occurrence.
	Equation~\eqref{deletion-exact-recursion} remains a rational identity:
	for any ordering of the surviving sites, the successive ratios telescope
	to $P_{U_h\setminus D_{v,a}}/P_{U_h\setminus\{v\}}$.
	Thus histories ending at the same site may use different orders without
	changing the exact deletion ratio or the exact radius. The finite-memory
	bound can nevertheless change, as the next subsection illustrates even
	for orders fixed at each vertex.
	
	For a finite-memory computation, the ordering rule must be part of the
	state specification. Fix $q\ge0$ and a deterministic policy $\pi$,
	independent of the finite region, that assigns an order
	$\prec_{s;v,a}$ to each retained state $s$ ending at $v$ and each option
	$a$. A move records its actual departure set
	\begin{equation}\label{eq:history-dependent-departure}
		\mathcal D_s(v,a,u)
		=\{v\}\cup\{w\in D_{v,a}\setminus\{v\}:w\prec_{s;v,a}u\}.
	\end{equation}
	The state retains the last at most $q$ moves, each decorated by this set;
	$B_q(s)$ is their union. Starting from every one-site state, test
	availability and legality using $B_q(s)$, append the decorated move, and
	then discard the oldest move if necessary. Let $\mathcal S_q^\pi$ be the
	states reachable by this rule. For $q=0$ only the endpoint is retained.
	Use~\eqref{deletion-memory-update} with these states and successors, and
	denote the resulting update by $F_{q,\mathbf p}^\pi$.
	In~\eqref{eq:history-dependent-departure} the prefix is taken in the
	\emph{full} ordered deletion support, including sites currently blocked.
	Previously recorded departures are never recomputed after truncation;
	the undecorated suffix alone need not determine them.
	
	\begin{proposition}[Certificates with a history-dependent policy]
		\label{prop:history-dependent-certificates}
		Every $x\in[0,1)^{\mathcal S_q^\pi}$ satisfying
		$F_{q,\mathbf p}^\pi(x)\le x$ certifies zero-freeness of every finite
		$Z_U$ throughout $|z_\tau|\le p_\tau$.
		If a group $\Gamma$ preserves the unordered local data and $\mathbf p$,
		has finitely many site orbits, and the policy satisfies
		\begin{equation}\label{eq:history-policy-equivariance}
			w\prec_{s;v,a}u
			\quad\Longleftrightarrow\quad
			\gamma w\prec_{\gamma s;\gamma v,\gamma a}\gamma u
			\qquad(\gamma\in\Gamma),
		\end{equation}
		then its orbits on $\mathcal S_q^\pi$ form a finite grouped presentation.
	\end{proposition}
	\begin{proof}
		In each finite region build the exact tree using, at every occurrence,
		the order prescribed by $\pi$ on its retained decorated suffix.
		Inductively, that suffix is a reachable memory state: every retained
		departure is an actual past departure, so its union is contained in
		the full deleted set. Hence each exact option and child is allowed in
		the memory row, and its recorded departure and successor agree.
		Assigning $x_s$ to an exact occurrence with suffix $s$ therefore gives
		a supersolution on its exact tree. The finite-tree argument in
		Theorem~\ref{thm:general-memory-soundness} proves zero-freeness.
		This comparison uses the same policy in the exact and memory trees.
		
		Under~\eqref{eq:history-policy-equivariance}, $\Gamma$ acts on
		decorated states by transporting every site, option, and recorded set.
		It commutes with the append-and-truncate rule and preserves the
		weighted multiset of child types in each option. Thus orbit classes
		have identical rows. To see finiteness, move the first site to a
		representative of one of the finitely many site orbits. There are
		only finitely many sequences of at most $q$ moves from that site,
		and each move has only finitely many possible departure decorations,
		because every option set and deletion support is finite.
	\end{proof}
	
	For independent sets on a periodic graph $(G,\Gamma)$, such policies
	can be chosen on all possible decorated states first, then restricted
	to reachable states. Select an order of the endpoint's neighborhood at
	each representative decorated state and transport it by $\Gamma$.
	The transporter is unique: an element fixing a decorated state fixes
	its endpoint, and the periodicity group acts freely on vertices.
	Different history orbits with the same endpoint orbit may receive
	different orders. Finiteness concerns orbits of \emph{decorated states},
	not just vertex orbits. More generally, a finite type map gives an exact
	grouped presentation precisely when the weighted option rows and child
	type multiplicities are constant on its classes. Arbitrary dependence
	on the entire history does not by itself ensure this finite-state
	property. Likewise, the nesting theorem for a fixed ordered
	representation is not a comparison between independently chosen
	policies at different memory lengths.
	
	\subsection{Local-order dependence at memory one}
	\label{app:K3-order-dependence}
	
	\label{ex:K3-order-dependence}
	On $K_3$, cyclic early-neighbor choices have threshold $1/4$, whereas
	early choices $0\mapsto1$, $1\mapsto0$, $2\mapsto0$ have threshold
	$\lambda_*=0.307978528\ldots$:
	\begin{align}
		\lambda_{1,\prec_{\rm cyc}}^{\HC}(K_3)&=\frac14,
		\label{eq:K3-cyclic-threshold}\\
		\lambda_{1,\prec_{\rm tail}}^{\HC}(K_3)&=\lambda_*,\qquad
		1-5\lambda_*+6\lambda_*^2-\lambda_*^3=0.
		\label{eq:K3-tail-threshold}
	\end{align}
	The second pattern is induced by the global vertex order $0\prec1\prec2$.
	Thus eliminating the early-choice cycle improves this finite-memory bound,
	although the exact radius is order-independent. The calculation is as follows.
	At each vertex, call the first of its two neighbors in the chosen local order
	\emph{early} and the second \emph{late}.  A memory-one state is an oriented
	edge $v\to u$, recording the vertex from which the walk has just arrived.
	
	If $u$ was the late choice at~$v$, then the step $v\to u$ spurned the third
	vertex of the triangle.  No continuation is legal, so the recursive value at
	that state is simply~$\lambda$.  If $u$ was the early choice, the third vertex
	$w$ is the unique legal child, and the recursive equality is
	\begin{equation}\label{eq:K3-early-recursion-appendix}
		x_{v\to u}=\frac{\lambda}{1-x_{u\to w}}.
	\end{equation}
	The zero-iteration argument in Proposition~\ref{prop:general-finite-presentation} shows that a certificate with all
	coordinates strictly below~$1$ exists exactly while iteration of this finite
	increasing system from the zero vector converges to a fixed point below~$1$.
	
	First suppose that the three early-neighbor choices form the directed cycle
	$0\mapsto1\mapsto2\mapsto0$.  The three nonterminal states lie on a cycle of
	the strictly increasing scalar map $x\mapsto\lambda/(1-x)$ and hence have the
	same value.  They satisfy
	\[
	x=\frac{\lambda}{1-x}.
	\]
	A solution in~$(0,1)$ exists precisely for $\lambda\le1/4$.  At the endpoint
	$x=1/2$, and the value computed at each one-vertex startup state is
	$2/3<1$.  This proves~\eqref{eq:K3-cyclic-threshold}.
	
	Now choose early neighbors
	$0\mapsto1$, $1\mapsto0$, and $2\mapsto0$.  The early states
	$0\to1$ and $1\to0$ each point to a terminal late state, so both have value
	\[
	a=\frac{\lambda}{1-\lambda}.
	\]
	The remaining early state points to $0\to1$ and has value
	\[
	b=\frac{\lambda}{1-a}
	=\frac{\lambda(1-\lambda)}{1-2\lambda}.
	\]
	Among the three one-vertex startup states, the first one to reach $1$ is the state at vertex~$2$.  Its value is
	\begin{equation}\label{eq:K3-startup-tail-appendix}
		y_2
		=\frac{\lambda}{(1-b)(1-\lambda)}
		=\frac{\lambda(1-2\lambda)}
		{(1-3\lambda+\lambda^2)(1-\lambda)}.
	\end{equation}
	It reaches~$1$ at the unique root~$\lambda_*$ in~$(0,1/3)$ of
	$
	g(\lambda)=1-5\lambda+6\lambda^2-\lambda^3=0.
	$
	Indeed, $g(0)>0$, $g(1/3)<0$, and
	$g'(\lambda)=-5+12\lambda-3\lambda^2<0$ on~$[0,1/3]$.  Apart from the finite
	components just displayed, the directed state graph below the startup states has
	no directed cycle.  The other startup values are $y_0=y_1=\lambda/(1-2\lambda)<1$ for
	$\lambda<1/3$, and all edge-state values are below $1$ in this interval.
	The same zero-iteration argument therefore shows that certificates
	exist precisely below $\lambda_*$; at $\lambda_*$ the value $y_2=1$
	excludes a strict certificate.  This proves~\eqref{eq:K3-tail-threshold}.
	
	\subsection{Lattice computations and certificate data}
	\label{app:lattice-reproducibility}

    We use the effective finite grouped presentation of the memory-$q$ state directed graph for independent sets on periodic graphs supplied by Proposition~\ref{prop:periodic-effective-presentation}.
    
    In our computations, the choice of local orders affected both the bounds and memory requirements. We used a history-independent local order for the cubic, triangular and hexagonal lattices, and an order depending on the last step for the square lattice. The latter policy places the forward direction at the greater end and the backward direction at the smaller end. For example, after an eastward step, the order is $E>N>S>W$. Continuing east therefore spurns the north, south and west neighbors of the departure vertex; the west neighbor is already blocked by the preceding step. Intuitively, this policy places stronger pruning on straight continuations, which can otherwise persist without encountering a short cycle, similarly to the example in Subsection~\ref{app:K3-order-dependence}. Conversely, the least-pruned nonbacktracking choice is a right turn: successive such turns attempt to close a unit square, which a short retained history already excludes. With a constant directional order, the least-pruned choice can instead be repeated indefinitely along a straight walk. The adaptive policy thus concentrates additional pruning on continuations that receive less restriction from short-cycle exclusions and was observed to offer an improvement at finite memory. For this local order policy, from the decorated state framework of Proposition~\ref{prop:history-dependent-certificates}, we would need to construct four direction-conditioned state trees for the square lattice’s single vertex-orbit representative, one for each possible incoming direction. However, taking advantage of additional rotational symmetry, we notice that these four state trees are isomoprhic and, thus, we need only store a single normalized state system.
	
	The comparison columns refer to the asymmetric Local
	Lemma~\cite{erdos-lovasz,dobrushin},
	the cluster-expansion Local Lemma~\cite{bissacot}, the walk criteria
	of~\cite{achlioptas-zampetakis-icalp}, and the decomposition Local
	Lemma~\cite{kolipaka-szegedy-xu}. The ``Our work'' column records our lower bound for the each lattice. We have verified all our results with exact-arithmetic certificates.
	The last column gives numerical estimates, except for the triangular
	lattice, whose exact value is $(5\sqrt5-11)/2=0.09016994\ldots$
	by Baxter's solution~\cite{baxter-hard-hexagons}. 
    For the remaining  numerical estimates we refer the reader to~\cite{{todo-negative-fugacity}}.
	
	% Numerical entries transcribed from WalkLLL.pdf, Table 1, p. 5.
	% That draft's table differs from arXiv:2111.08837v1, Table 1.
	\begin{table}[H]
		\centering
		\small
		\setlength{\tabcolsep}{3.0pt}
		\begin{tabular}{@{}lcrccrc@{}}
			\toprule
			Graph & Asymmetric & Cluster & Non-back & Decomposition & Our work & Numerical \\
			\midrule
			Square $\mathbb Z^2$ & $0.0819$ & $0.0896$ & $0.1054$ & $0.1130$ & $q = 20: \mathbf{0.1192}$ & $0.1193$ \\
			Cubic $\mathbb Z^3$ & $0.0566$ & $0.0601$ & $0.0669$ & $0.0702$ & $q = 11: \mathbf{0.0741}$ & $0.0744$ \\
			Triangular & $0.0566$ & $0.0776$ & $0.0811$ & $0.0811$ & $q = 14: \mathbf{0.0899}$ & $0.0902$ \\
			Hexagonal & $0.1054$ & $0.1190$ & $0.1481$ & $0.1481$ & $q = 19: \mathbf{0.1545}$ & $0.1547$ \\
			\bottomrule
		\end{tabular}
		\caption{Lattice lower bound comparison. The first
		five method columns concern lower bounds; the final column gives
		numerical or exact threshold values, rounded as displayed, and does
		not supply certified lower bounds.}
		\label{tab:lattice-calibration}
	\end{table}

\section*{AI methodology}
	\label{sec:ai-methodology}
	\addcontentsline{toc}{section}{AI methodology}

	Generative AI was used as both a research and writing aid in developing and revising this manuscript; these uses extend beyond copy editing. OpenAI ChatGPT contributed to the formulation of the general positive deletion
	framework; the development, checking, and revision of the exactness,
	completeness, and coefficient-locality arguments; the comparison with the
	Patel--Regts framework; and the organization and editing of the
	exposition. OpenAI ChatGPT also assisted with the development of the codes for the exact-arithmetic certificates for our lower bounds. The authors remain fully responsible for the correctness, originality, and attribution of all content.


\clearpage
	\begin{thebibliography}{BFPS11}\raggedright
		
		\bibitem[AZ21]{achlioptas-zampetakis-icalp}
		D. Achlioptas and K. Zampetakis,
		\emph{Local Approximations of the Independent Set Polynomial},
		in \emph{48th International Colloquium on Automata, Languages, and
			Programming (ICALP 2021)}, LIPIcs 198 (2021), Article 8, 1--16.
		\doi{10.4230/LIPIcs.ICALP.2021.8}.
		
		% \bibitem[AZ21b]{achlioptas-zampetakis-arxiv}
		% D. Achlioptas and K. Zampetakis,
		% \emph{The Lov\'asz Local Lemma Is Not About Probability},
		% unpublished manuscript, 2021; available as \arxiv{2111.08837}.
		
		\bibitem[Bar17]{barvinok-book}
		A. Barvinok,
		\emph{Combinatorics and Complexity of Partition Functions},
		Algorithms and Combinatorics, vol.~30, Springer, Cham, 2017.
		\doi{10.1007/978-3-319-51829-9}.
		
		\bibitem[Bax80]{baxter-hard-hexagons}
		R. J. Baxter,
		\emph{Hard hexagons: exact solution},
		J. Phys. A: Math. Gen. \textbf{13} (1980), L61--L70.
		\doi{10.1088/0305-4470/13/3/007}.
		
		\bibitem[BGK$^+$07]{bayati-matchings}
		M. Bayati, D. Gamarnik, D. Katz, C. Nair, and P. Tetali,
		\emph{Simple deterministic approximation algorithms for counting matchings},
		in \emph{Proceedings of the 39th Annual ACM Symposium on Theory of
			Computing (STOC 2007)}, ACM, New York, 2007, 122--127.
		\doi{10.1145/1250790.1250809}.
		
		\bibitem[BFP10]{bissacot-polymer}
		R. Bissacot, R. Fern\'andez, and A. Procacci,
		\emph{On the convergence of cluster expansions for polymer gases},
		J. Stat. Phys. \textbf{139} (2010), 598--617.
		\doi{10.1007/s10955-010-9956-1}.
		
		\bibitem[BFPS11]{bissacot}
		R. Bissacot, R. Fern\'andez, A. Procacci, and B. Scoppola,
		\emph{An improvement of the Lov\'asz Local Lemma via cluster expansion},
		Combin. Probab. Comput. \textbf{20} (2011), no.~5, 709--719.
		\doi{10.1017/S0963548311000253}.

        \bibitem[BS10]{BorceaStreinu2010}
        C. S. Borcea and I. Streinu,
        \emph{Periodic frameworks and flexibility},
        Proc. R. Soc. A \textbf{466} (2010), no.~2121, 2633--2649.
        \doi{10.1098/rspa.2009.0676}.
        
		% \bibitem[CLV21]{chen-liu-vigoda}
		% Z. Chen, K. Liu, and E. Vigoda,
		% \emph{Spectral independence via stability and applications to Holant-type
		% 	problems},
		% in \emph{Proceedings of the 62nd Annual IEEE Symposium on Foundations of
		% 	Computer Science (FOCS 2021)}, IEEE, 2021, 149--160.
		% \doi{10.1109/FOCS52979.2021.00023}.
		
		\bibitem[Dob96]{dobrushin}
		R. L. Dobrushin,
		\emph{Estimates of semi-invariants for the Ising model at low temperatures},
		in \emph{Topics in Statistical and Theoretical Physics},
		Amer. Math. Soc. Transl. Ser.~2, \textbf{177},
		Amer. Math. Soc., Providence, RI, 1996, 59--81.
		
		\bibitem[EL75]{erdos-lovasz}
		P. Erd\H{o}s and L. Lov\'asz,
		\emph{Problems and results on $3$-chromatic hypergraphs and some related
			questions},
		in \emph{Infinite and Finite Sets}, Colloq. Math. Soc. J\'anos Bolyai
		\textbf{10}, North-Holland, Amsterdam, 1975, 609--627.
		
		\bibitem[FP07]{fernandez-procacci}
		R. Fern\'andez and A. Procacci,
		\emph{Cluster expansion for abstract polymer models: New bounds from an old
			approach},
		Comm. Math. Phys. \textbf{274} (2007), 123--140.
		\doi{10.1007/s00220-007-0279-2}.
		
		\bibitem[GG\v{S}17]{galanis-goldberg-stefankovic}
		A. Galanis, L. A. Goldberg, and D. \v{S}tefankovi\v{c},
		\emph{Inapproximability of the independent set polynomial below the
			Shearer threshold},
		in \emph{44th International Colloquium on Automata, Languages, and
			Programming (ICALP 2017)}, LIPIcs 80 (2017), Article 28, 1--13.
		\doi{10.4230/LIPIcs.ICALP.2017.28}.
		
		\bibitem[God81]{godsil-walks}
		C. D. Godsil,
		\emph{Matchings and walks in graphs},
		J. Graph Theory \textbf{5} (1981), no.~3, 285--297.
		\doi{10.1002/jgt.3190050310}.
		
		% \bibitem[God95]{godsil-path}
		% C. D. Godsil,
		% \emph{Algebraic matching theory},
		% Electron. J. Combin. \textbf{2} (1995), Research Paper 8.
		% \doi{10.37236/1202}.
		
		\bibitem[GK71]{gruber-kunz}
		C. Gruber and H. Kunz,
		\emph{General properties of polymer systems},
		Comm. Math. Phys. \textbf{22} (1971), 133--161.
		\doi{10.1007/BF01646796}.
		
		\bibitem[HSV18]{harvey-srivastava-vondrak}
		N. J. A. Harvey, P. Srivastava, and J. Vondr\'ak,
		\emph{Computing the independence polynomial: from the tree threshold down
			to the roots},
		in \emph{Proceedings of the 29th Annual ACM-SIAM Symposium on Discrete
			Algorithms (SODA 2018)}, SIAM, Philadelphia, PA, 2018, 1557--1576.
		\doi{10.1137/1.9781611975031.102}.
		
		\bibitem[HL72]{heilmann-lieb}
		O. J. Heilmann and E. H. Lieb,
		\emph{Theory of monomer--dimer systems},
		Comm. Math. Phys. \textbf{25} (1972), no.~3, 190--232.
		\doi{10.1007/BF01877590}.
		
		% \bibitem[HPR20]{helmuth-perkins-regts}
		% T. Helmuth, W. Perkins, and G. Regts,
		% \emph{Algorithmic Pirogov--Sinai theory},
		% Probab. Theory Related Fields \textbf{176} (2020), 851--895.
		% \doi{10.1007/s00440-019-00928-y}.
		
		% \bibitem[JVV86]{jerrum-valiant-vazirani}
		% M. R. Jerrum, L. G. Valiant, and V. V. Vazirani,
		% \emph{Random generation of combinatorial structures from a uniform
		% 	distribution},
		% Theoret. Comput. Sci. \textbf{43} (1986), 169--188.
		% \doi{10.1016/0304-3975(86)90174-X}.
		
		% \bibitem[KS11]{kolipaka-szegedy}
		% K. Kolipaka and M. Szegedy,
		% \emph{Moser and Tardos meet Lov\'asz},
		% in \emph{Proceedings of the 43rd Annual ACM Symposium on Theory of
		% 	Computing (STOC 2011)}, ACM, New York, 2011, 235--244.
		% \doi{10.1145/1993636.1993669}.
		
		\bibitem[KSX12]{kolipaka-szegedy-xu}
		K. Kolipaka, M. Szegedy, and Y. Xu,
		\emph{A sharper Local Lemma with improved applications},
		in \emph{Approximation, Randomization, and Combinatorial Optimization.
			Algorithms and Techniques (APPROX/RANDOM 2012)},
		Lecture Notes in Comput. Sci. \textbf{7408}, Springer, Heidelberg, 2012,
		603--614.
		\doi{10.1007/978-3-642-32512-0_51}.

        
		
		\bibitem[KP86]{kotecky-preiss}
		R. Koteck\'y and D. Preiss,
		\emph{Cluster expansion for abstract polymer models},
		Comm. Math. Phys. \textbf{103} (1986), no.~3, 491--498.
		\doi{10.1007/BF01211762}.


        \bibitem[LY52]{lee-yang}
		T. D. Lee and C. N. Yang,
		\emph{Statistical theory of equations of state and phase transitions.
			II. Lattice gas and Ising model},
		Phys. Rev. \textbf{87} (1952), no.~3, 410--419.
		\doi{10.1103/PhysRev.87.410}.

        
		% \bibitem[LSS25]{liu-sinclair-srivastava}
		% J. Liu, A. Sinclair, and P. Srivastava,
		% \emph{Correlation decay and partition function zeros: algorithms and
		% 	phase transitions},
		% SIAM J. Comput. \textbf{54} (2025), no.~4, FOCS19-200--FOCS19-252;
		% preliminary version in FOCS 2019. \doi{10.1137/20M1317384}.
		
		\bibitem[PR17]{patel-regts}
		V. Patel and G. Regts,
		\emph{Deterministic polynomial-time approximation algorithms for partition
			functions and graph polynomials},
		SIAM J. Comput. \textbf{46} (2017), no.~6, 1893--1919.
		\doi{10.1137/16M1101003}.
		
		% \bibitem[Pen63]{penrose}
		% O. Penrose,
		% \emph{Convergence of fugacity expansions for fluids and lattice gases},
		% J. Math. Phys. \textbf{4} (1963), no.~10, 1312--1320.
		% \doi{10.1063/1.1703906}.
		
		% \bibitem[PR19]{peters-regts}
		% H. Peters and G. Regts,
		% \emph{On a conjecture of Sokal concerning roots of the independence
		% 	polynomial},
		% Michigan Math. J. \textbf{68} (2019), 33--55.
		% \doi{10.1307/mmj/1541667626}.
		
		\bibitem[SS05]{scott-sokal}
		A. D. Scott and A. D. Sokal,
		\emph{The repulsive lattice gas, the independent-set polynomial, and the
			Lov\'asz Local Lemma},
		J. Stat. Phys. \textbf{118} (2005), 1151--1261.
		\doi{10.1007/s10955-004-2055-4}.
		
		% \bibitem[SS20]{shao-sun}
		% S. Shao and Y. Sun,
		% \emph{Contraction: a unified perspective of correlation decay and
		% 	zero-freeness of 2-spin systems},
		% in \emph{47th International Colloquium on Automata, Languages, and
		% 	Programming (ICALP 2020)}, LIPIcs 168 (2020), Article 96, 1--15.
		% \doi{10.4230/LIPIcs.ICALP.2020.96}.
		
		\bibitem[She85]{shearer}
		J. B. Shearer,
		\emph{On a problem of Spencer},
		Combinatorica \textbf{5} (1985), no.~3, 241--245.
		
		% \bibitem[SS\v{S}Y17]{sinclair-connective}
		% A. Sinclair, P. Srivastava, D. \v{S}tefankovi\v{c}, and Y. Yin,
		% \emph{Spatial mixing and the connective constant: optimal bounds},
		% Probab. Theory Related Fields \textbf{168} (2017), 153--197.
		% \doi{10.1007/s00440-016-0708-2}.
		
		\bibitem[Tod99]{todo-negative-fugacity}
		S. Todo,
		\emph{Transfer-matrix study of negative-fugacity singularity of hard-core
			lattice gas},
		Int. J. Mod. Phys. C \textbf{10} (1999), no.~4, 517--529.
		\doi{10.1142/S0129183199000401}.
		
		\bibitem[Wei06]{weitz}
		D. Weitz,
		\emph{Counting independent sets up to the tree threshold},
		in \emph{Proceedings of the 38th Annual ACM Symposium on Theory of Computing
			(STOC 2006)}, ACM, New York, 2006, 140--149.
		\doi{10.1145/1132516.1132538}.
      
       \bibitem[YL52]{yang-lee}
		C. N. Yang and T. D. Lee,
		\emph{Statistical theory of equations of state and phase transitions.
			I. Theory of condensation},
		Phys. Rev. \textbf{87} (1952), no.~3, 404--409.
		\doi{10.1103/PhysRev.87.404}.
        




		
	\end{thebibliography}
\end{document}